\documentclass[11pt, DIV=12]{scrarticle}
\usepackage{iftex}
\ifPDFTeX
	\usepackage[utf8]{inputenc}
\else
	\usepackage[utf8]{luainputenc}
\fi
\usepackage[T1]{fontenc}
\usepackage[UKenglish]{babel}
\usepackage{amsmath, amsfonts, amsthm, amssymb, mathtools, stmaryrd}

\usepackage{tikz}
\usetikzlibrary{arrows,arrows.meta,backgrounds,positioning,fit,calc,babel}

\usepackage{xcolor}
\definecolor{darkblue}{rgb}{0.0, 0.0, 0.5}
\usepackage[
    colorlinks,
    linkcolor=darkblue,
    citecolor=darkblue,
    urlcolor=darkblue,
    pdftitle={Oddomorphing a Vortex: A Proof of the Weak Roberson Conjecture}]{hyperref}
\usepackage[nameinlink,capitalize]{cleveref}

\usepackage{csquotes}
\usepackage[osf,sc]{mathpazo}
\addtokomafont{disposition}{\normalfont\bfseries}
\usepackage{microtype}
\usepackage{enumitem}
\usepackage{booktabs}

\definecolor[named]{lipicsGray}{rgb}{0.31,0.31,0.33}
\definecolor[named]{lipicsBulletGray}{rgb}{0.60,0.60,0.61}
\definecolor[named]{lipicsYellow}{rgb}{0.99,0.78,0.07}

\recalctypearea

\theoremstyle{definition}
\newtheorem{definition}{Definition}[section]

\newtheorem{remark}[definition]{Remark}

\theoremstyle{plain}
\newtheorem{lemma}[definition]{Lemma}
\newtheorem{corollary}[definition]{Corollary}
\newtheorem{theorem}[definition]{Theorem}

\newtheorem{proposition}[definition]{Proposition}
\newtheorem{observation}[definition]{Observation}
\Crefname{observation}{Observation}{Observation}

\Crefname{fact}{Fact}{Facts}
\Crefname{conjecture}{Conjecture}{Conjectures}
\Crefname{setup}{Setup}{Setups}

\theoremstyle{remark}
\newtheorem{claim}[definition]{Claim}
\Crefname{claim}{Claim}{Claims}
\setlist[enumerate, 1]{font=\upshape, noitemsep, nolistsep}
\setlist[itemize, 1]{noitemsep, nolistsep,font=\upshape}

\DeclareMathOperator{\dd}{dd}
\DeclareMathOperator{\eg}{eg}
\DeclareMathOperator{\id}{id}
\DeclareMathOperator{\cl}{cl}
\DeclareMathOperator{\bd}{bd}

\DeclareMathOperator{\inter}{int}
\DeclareMathOperator{\disk}{\mathbb{D}}

\newenvironment{claimproof}[1][Proof of Claim]{\begin{proof}[#1] }{ \end{proof}}

\renewcommand{\phi}{\varphi}
\renewcommand{\epsilon}{\varepsilon}

\newcommand{\cF}{\mathcal{F}}
\newcommand{\cV}{\mathcal{V}}
\newcommand{\cA}{\mathcal{A}}

\newcommand{\mV}{\overline{\mathcal{V}}}
\newcommand{\hF}{\widehat{F}}

\newcommand{\F}{\mathbb{F}_2}
\newcommand{\oddto}{\mathrel{\xrightarrow{\mathrm{odd}}}}
\newcommand{\noto}{\mathrel{\ooalign{$\oddto$\cr\hidewidth$\vcenter{\hbox{$\scriptstyle/$}}$\hidewidth\cr}}}

\title{Oddomorphing a Vortex: A Proof of the Weak\footnote{The fourth author would like to point out that they are not weak. They've been working out.} Roberson Conjecture}

\usepackage{authblk}

\author[1]{Arnar Kristjánsson}
\author[2]{Benjamin Moore}
\author[3]{Daniel Neuen}
\author[4]{David~{E.\@}~Roberson}
\author[5]{Tim Seppelt}
\author[5]{Ben Young}

\affil[1]{University of Cambridge, United Kingdom}
\affil[2]{University of Manitoba, Canada}
\affil[3]{Technische Universit\"at Dresden, Germany}
\affil[4]{Technical University of Denmark}
\affil[5]{IT-Universitetet i København, Denmark}

\usepackage{abstract}
\usepackage[textsize=scriptsize]{todonotes}

\begin{document}
\maketitle

\begin{abstract}
Two graphs $G$ and $H$ are \emph{homomorphism indistinguishable} over a graph class $\mathcal{F}$ if $G$ and $H$ admit the same number of homomorphisms from every graph $F \in \mathcal{F}$.
A classical result by Lovász (1967) shows that two graphs $G$ and $H$ are isomorphic if and only if they are homomorphism indistinguishable over all graphs.
More recently, characterisations of quantum isomorphism and logical equivalences as homomorphism indistinguishability relations over natural graph classes have motivated building a theory of homomorphism indistinguishability.

A cornerstone of this theory is a conjecture of Roberson asserting that homomorphism indistinguishability over every proper minor-closed graph class is a relation strictly coarser than graph isomorphism. 
We prove this conjecture using Roberson's oddomorphisms and the graph minor structure theory of Robertson--Seymour.
\end{abstract}

\vfill

\begin{small}
\paragraph*{Funding statement.}
AK was funded in part by UK Research and Innovation (UKRI) under the UK government’s Horizon Europe funding guarantee: grant number EP/X028259/1. \\
DR was funded by the Carlsberg Foundation Semper Ardens: Accelerate grant CF21-0682 — “Quantum Graph Theory”. \\
BY and TS were funded by the European Union (ERC, CountHom, 101077083).
Views and opinions expressed are however those of the author(s) only and do not necessarily reflect those of the European Union or the European Research Council Executive Agency.
Neither the European Union nor the granting authority can be held responsible for them.
\end{small}

\newpage
\tableofcontents
\newpage

\section{Introduction}
\label{sec:intro}

Two graphs $G$ and $H$ are \emph{homomorphism indistinguishable} over a graph class~$\cF$, in symbols $G \equiv_{\cF} H$, if they admit the same number of homomorphisms from every graph $F \in \cF$.
Lov\'asz~\cite{lovasz_operations_1967} showed that two graphs are isomorphic if, and only if, they are homomorphism indistinguishable over all graphs.
Dvo\v{r}\'ak \cite{dvorak_recognizing_2010} (and independently Dell, Grohe, and Rattan~\cite{dell_lovasz_2018}) showed that two graphs are not distinguished by the $k$-dimensional Weisfeiler--Leman algorithm if, and only if, they are homomorphism indistinguishability over all graphs of treewidth $\leq k$.
Man\v{c}inska and Roberson \cite{mancinska_quantum_2020} showed that two graphs are quantum isomorphic \cite{atserias_quantum_2019} if, and only if, they are homomorphism indistinguishable over all planar graphs.

Subsequently, a multitude of natural graph isomorphism relaxations from finite model theory \cite{grohe_counting_2020,schindling_homomorphism_2025,AFSS26,montacute_pebble-relation_2024}, invariant theory \cite{cai_vanishing_2025}, machine learning \cite{gai_homomorphism_2025,zhang_beyond_2024,xu_how_2019,morris_weisfeiler_2019,cerny_caterpillar_2025}, category theory \cite{dawar_lovasz-type_2021,montacute_pebble-relation_2024,abramsky_discrete_2022}, algebraic graph theory \cite{rattan_weisfeiler-leman_2023,grohe_homomorphism_2025}, quantum information \cite{kar_npa_2025}, and optimisation \cite{roberson_lasserre_2024} have been characterised as homomorphism indistinguishability relations.
The plenitude of such characterisations has motivated developing a theory of homomorphism indistinguishability, which can be broadly organised into the following three strands: 
The first concerns the interplay between the computational complexity of homomorphism indistinguishability relations $\equiv_{\mathcal{F}}$ and graph- and model-theoretic properties of the graph class~$\mathcal{F}$ \cite{seppelt_algorithmic_2024,cerny_homomorphism_2025,curticapean_dense_2026},
the second abstract properties of homomorphism indistinguishability relations \cite{seppelt_logical_2024,atserias_expressive_2021,bruyn_topological_2026,abramsky_discrete_2022}, and the third
the distinguishing power of homomorphism indistinguishability relations \cite{roberson_oddomorphisms_2022,neuen_homomorphism-distinguishing_2024,neuen_distinguishing_2026}.
Here, the central question is which graph classes $\mathcal{F}$ induce a homomorphism indistinguishability relation $\equiv_{\mathcal{F}}$ that is coarser than isomorphism~$\cong$.

Already Lov\'asz \cite{lovasz_operations_1967} observed that there are proper graph classes, e.g., the class of connected graphs, whose homomorphism indistinguishability relation coincides with isomorphism.
More involved examples were exhibited by Dvo\v{r}\'ak and Neuen--Seppelt \cite{dvorak_recognizing_2010,neuen_distinguishing_2026}, who showed respectively that homomorphism indistinguishability over $2$-degenerate graphs and over $K_5$\nobreakdash-topological-minor-free graphs is isomorphism.
On the hand, Roberson~\cite{roberson_oddomorphisms_2022} observed that most known homomorphism indistinguishability characterisations involve minor-closed graph classes and conjectured that every homomorphism indistinguishability relation over a proper minor-closed graph class is strictly coarser than isomorphism.
This conjecture, constituting the central hypothesis regarding the distinguishing power of homomorphism indistinguishability, has received significant attention in recent years \cite{neuen_homomorphism-distinguishing_2024,neuen_distinguishing_2026,seppelt_homomorphism_2024,jimenez_homomorphism_2026,kristjansson_counterexamples_2026,kristjansson_oddomorphisms_2026,AFSS26,schindling_homomorphism_2025,zhang_beyond_2024,gai_homomorphism_2025}.
Concluding this line of work, we resolve Roberson's conjecture in the affirmative.

\begin{theorem}\label{thm:conjecture}
    For every $t \geq 1$,
    there exist non-isomorphic graphs $G$ and $H$ that are homomorphism indistinguishable over all  $K_t$-minor-free graphs.
\end{theorem}

In particular, via the characterizations of \cite{dvorak_recognizing_2010,dell_lovasz_2018}, \cref{thm:conjecture} widely generalizes a classic result by Cai--Fürer--Immerman \cite{cai_optimal_1992} showing that there are non-isomorphic graphs that are equivalent under the $k$-dimensional Weisfeiler--Leman algorithm (equivalently, homomorphism indistinguishable over graphs of treewidth $\leq k$), as well as other separations, e.g., for quantum isomorphism \cite{atserias_quantum_2019}.

\subsection*{Techniques}

Proving \cref{thm:conjecture} requires constructing highly indistinguishable yet non-isomorphic graphs.
The canonical source for such graphs is the CFI construction of Cai, F\"urer, and Immerman \cite{cai_optimal_1992}, which underpins lower bounds across finite model theory \cite{grohe_compressing_2025,atserias_affine_2009,rossman_equi-rank_2025},
proof complexity \cite{de_rezende_truly_2025}, 
algebraic complexity \cite{dawar_symmetric_2020,dawar_symmetric_2025,dwivedi_lower_2026}, and counting complexity \cite{Curticapean24,roth_parameterised_2026}.
The CFI construction maps a graph $G$, the \emph{base graph}, to two non-isomorphic graphs $G_0$ and $G_1$, the \emph{even} and \emph{odd CFI graphs} of $G$. Intuitively, the more complicated the graph $G$ is, the more indistinguishable $G_0$ and $G_1$ are.

In our language \cite{dvorak_recognizing_2010,dell_lovasz_2018},
Cai, F\"urer, and Immerman \cite{cai_optimal_1992} showed that, for every $k \geq 1$, there exist non-isomorphic graphs $G$ and $H$ that are homomorphism indistinguishable over all graphs of treewidth $\leq k$.
Here, $G$ and $H$ are taken to be the CFI graphs of a graph of treewidth~$> k$.
Our \cref{thm:conjecture} vastly generalises this results and necessitates a refined analysis of the CFI construction.
In particular, we must overcome the lack of a characterisation of the homomorphism indistinguishability relation over $K_t$-minor-free graphs.
In contrast, the characterisation of homomorphism indistinguishability over bounded-treewidth graphs in terms of finite model theory underpins virtually all analyses of the CFI construction.
More precisely, in this case, the indistinguishability of the CFI graphs is proven by playing the so-called bijective pebble game  \cite{hella_logical_1996} rather than directly counting homomorphisms.
For homomorphism indistinguishability over $K_t$-minor-free graphs, no such characterisation is available.

Roberson \cite{roberson_oddomorphisms_2022} introduced a method for analysing CFI graphs that does not rely on characterisations of the homomorphism indistinguishability relation.
He showed the following lemma, which gives a combinatorial criterion for homomorphism indistinguishability of CFI graphs.
Here, $\hom(F, G)$ denotes the number of homomorphisms from~$F$ to~$G$.

\begin{lemma}[{\cite[Theorem~3.13]{roberson_oddomorphisms_2022}}]\label{thm:roberson313}
    Let $F$ be a graph and $G$ a connected graph, and let $G_0$ and $G_1$ be the even and the odd CFI graphs of $G$.
    It holds that $\hom(F, G_0) \neq \hom(F, G_1)$
    if, and only if, $F$~admits a weak oddomorphism to $G$.
\end{lemma}

A \emph{weak oddomorphism} is a homomorphism satisfying certain parity conditions, see \cref{def:oddomorphism}.
Given \cref{thm:roberson313}, our main result \cref{thm:conjecture} follows from the following theorem.
This path was suggested in \cite[Question~7]{roberson_oddomorphisms_2022}, which \cref{thm:main} answers affirmatively.

\begin{theorem} \label{thm:main}
    For every $t \geq 1$, there exists an $N \geq 2$ such that no $K_t$-minor-free graph admits a weak oddomorphism to $K_N$.
\end{theorem}

Our proof of \cref{thm:main} heavily relies on the graph minor structure theorem of Robertson and Seymour \cite{robertson_graph_2003}. They showed that every $K_t$-minor-free graph is a clique-sum of graphs that can be almost embedded on a surface $\Sigma$ of bounded Euler genus. 
A graph is \emph{almost embeddable on $\Sigma$} if it can be obtained from a graph embedded on $\Sigma$ by attaching bounded-pathwidth graphs to a bounded number of faces (so-called \emph{vortices}) and adding a bounded number of arbitrarily connected vertices (so-called \emph{apices}). Here, the size of the clique-sums, the genus of $\Sigma$, the number and width of the vortices, and the number of apices are bounded by some function of~$t$.

In \cite{neuen_distinguishing_2026},
Neuen and Seppelt showed the analogue of \cref{thm:main} for $H$-minor-free graphs whose structure theory does not exhibit vortices, i.e., graphs of bounded \emph{vortex-free Hadwiger number} \cite{thilikos_killing_2022}.
Their arguments for handling apices and clique-sums (\cref{lem:apices,lem:clique-sums}) carry over verbatim to the $K_t$-minor-free case.
Dealing with the remaining class $\mathcal{V}_{e, \ell, k}$ of graphs that can be embedded on surface of genus $\leq e$ with $\le \ell$ vortices of width $\le k$, is what most of this work is concerned with.

To this end, we first reduce from $\mathcal{V}_{e, \ell, k}$ to $\mathcal{V}_{0, 1, k}$ using topological arguments (\cref{thm:reduce_genus_vortex}).
More precisely, we show that among sufficiently many vertex-disjoint connected subgraphs of a graph $F \in \mathcal{V}_{e, \ell, k}$ there exists one that is contained in $\mathcal{V}_{0,1,k}$, i.e., the class of graphs that is planar up to a single vortex of width $\leq k$.
This is an extension of the well-known fact that among $e+1$ vertex-disjoint connected subgraphs of a graph embedded on a surface of genus $\leq e$ there is one which is planar \cite{battle_additivity_1962,robertson_excluding_2024}, see \cite[Lemma~5.2]{neuen_distinguishing_2026}.
It is not hard to show that an oddomorphism $F \oddto K_{n \cdot m}$ induces oddomorphisms $F_i \oddto K_n$ for disjoint connected subgraphs $F_i$ of $F$ for $i \in [m]$.
By suitably choosing the parameters, we obtain an oddomorphism from a graph in $\mathcal{V}_{0,1,k}$ to a large clique from an oddomorphism assuming that there is an oddomorphism from a graph in  $\mathcal{V}_{e,\ell,k}$ to a large clique.

Now, to establish \cref{thm:main}, it suffices to show that no graph in $\mathcal{V}_{0,1,k}$
admits an oddomorphism to $K_n$ for sufficiently large $n$. To do this, we apply
very different techniques, rooted in combinatorial group theory. Roughly, we construct a finitely presented group
$\Gamma_n$, along with a distinguished element $e^* \in \Gamma_n$ 
and subgroup $L_{n,k} \leq \Gamma_n \in \mathbb{F}_2^n$, such that 
$F \in \mathcal{V}_{0,1,k}$ admits an oddomorphism to $K_n$ only if $e^* \in L_{n,k}$
(\cref{thm:group-obstruction}). Having translated our combinatorial condition to a group-theoretic one,
we apply group-theoretic techniques to show that $e^* \not\in L_{n,k}$ for sufficiently large $n$
(\cref{thm:separation}), completing the proof of \cref{thm:main}. 

The group $\Gamma_n$ is roughly analogous to the \emph{solution group} of a linear system over the
incidence matrix of $K_n$. Slofstra \cite{slofstra_tsirelson_2020} studied these solution groups
using (dual) van Kampen diagrams. These are planar graphs with dangling (one-ended) edges in
the outer face and whose edges are decorated by the involutions generating the solution group 
such that the product of the edges incident to each vertex is the identity, and hence
the \emph{boundary word} formed by the dangling edges is the identity.
Working with Slofstra's original solution groups, van Dobben de Bruyn and Roberson
\cite{roberson_private_2026} construct closed (i.e.~with no dangling edges) van Kampen diagrams from
planar graphs $F$ by decorating the edges according to a homomorphism from $F$ to $K_n$, and
observed that $F$ admits an oddomorphism to $K_n$ if and only if
such a diagram witnesses, via its empty boundary word, that 
a certain central involution $J$ -- a \emph{charge} which corresponds to the oddomorphism's parity 
constraints -- equals the identity. For vortex-planar~$F$, we view each half of 
every vortex edge as a dangling edge. Since both halves of a vortex edge are decorated by the same involution,
the boundary word is naturally expressible as a product of commutators in~$\Gamma_n$ (\cref{lem:parity}), and 
we define $L_{n,k}$ to be a restricted commutator subgroup that captures the boundary words arising from 
width-$k$ vortices. 

In our diagrams, the product of edges incident to a vertex $v$ of $F$ is the identity in 
$\Gamma_n$ if $v$ is even and is a local charge $s_i$ if $v$ is odd. 
Unlike the planar case's $J$, which is a central element and thus contributes to a global charge of the diagram,
$s_i$ is not necessarily central in $\Gamma_n$, and we cannot control its contribution to the boundary word
unless $v$ lies directly on the diagram's outer face. Thus we show in \cref{thm:boundary} that we may
assume that all odd vertices lie on the boundary of the vortex of $F$.
The proof of \cref{thm:boundary} relies on a weaker version of \cref{thm:main} stating that the set of
planar graphs is closed under weak oddomorphisms. This result is known using the characterisation \cite{mancinska_quantum_2020,arkhipov_extending_2012} of
homomorphism indistinguishability over planar graphs as quantum isomorphism \cite{roberson_oddomorphisms_2022},
but in \cref{sec:planarity} we give a short self-contained proof using the strong Hanani--Tutte theorem.
This resolves an open question of \cite{roberson_oddomorphisms_2022,neuen_distinguishing_2026}.

\subsection*{Related work}

The analogue of \cref{thm:conjecture} with immersions instead of minors was recently proven in \cite{jimenez_homomorphism_2026}. Since minors and immersions are incomparable, this result is only conceptually related to ours.
A combination of minors and immersions, so-called split-off minors, were studied in \cite{kristjansson_oddomorphisms_2026} in the context of Roberson's conjecture.
We refer to \cite{neuen_distinguishing_2026} for a detailed discussions of sparsity notions and distinguishing power of homomorphism indistinguishability relations.

\Cref{thm:conjecture} addresses one of two conjectures of Roberson~\cite{roberson_oddomorphisms_2022},
namely the weaker one.
The strong Roberson conjecture was recently refuted by Kristj\'ansson \cite{kristjansson_oddomorphisms_2026,kristjansson_counterexamples_2026}.
It asserted that every minor-closed graph class that is closed under disjoint unions is homomorphism distinguishing closed. 
A graph class $\mathcal{F}$ is \emph{homomorphism distinguishing closed} if, for every graph $F' \not\in \mathcal{F}$, the relation $\equiv_{\mathcal{F} \cup \{F'\}}$ is strictly finer than $\equiv_{\mathcal{F}}$.
Equivalently, one may define the \emph{homomorphism distinguishing closure} \cite{roberson_oddomorphisms_2022}
of a graph class $\mathcal{F}$ as the graph class
\[
    \cl(\mathcal{F}) 
    \coloneqq
    \{F \mid \forall G, H.\ G\equiv_{\mathcal{F}} H \implies \hom(F, G) = \hom(F, H)\}
\]
and declare $\mathcal{F}$ homomorphism distinguishing closed if $\cl(\mathcal{F}) = \mathcal{F}$.
Many natural minor-closed graph classes are known to be homomorphism distinguishing closed, e.g., planar graphs \cite{roberson_oddomorphisms_2022} (see also \cref{thm:planarity}), 
graphs of treewidth $\leq k$ \cite{neuen_homomorphism-distinguishing_2024},
pathwidth $\leq k$ \cite{seppelt_algorithmic_2024}, and
treedepth $\leq k$ \cite{AFSS26};
see \cite{neuen_distinguishing_2026} for further references.
Establishing homomorphism distinguishing closedness allows to prove tight lower bounds on descriptive complexity, e.g., in finite model theory \cite{schindling_homomorphism_2025,AFSS26}, machine learning \cite{zhang_beyond_2024,gai_homomorphism_2025,cerny_caterpillar_2025}, and optimization \cite{roberson_lasserre_2024}, on symmetric algebraic complexity \cite{dawar_symmetric_2025,dwivedi_lower_2026}, and on counting complexity \cite{roth_parameterised_2026,Curticapean24}.

The fact that the strong Roberson conjecture has been refuted creates a need to identify natural graph-theoretic conditions on a graph class $\mathcal{F}$ other than being minor- and union-closed that ensure that $\mathcal{F}$ is homomorphism distinguishing closed.
To that end, the homomorphism distinguishing closure has been studied from a topological and geometric perspective \cite{bruyn_topological_2026}.
Our results advance this line of work:
Together with \cite{seppelt_logical_2024},
our \cref{thm:conjecture} establishes that $\cl(\mathcal{F}) \supseteq \mathcal{F}$ is a proper minor-closed graph class whenever $\mathcal{F}$ is a proper minor-closed graph class.
Moreover, by \cref{rem:size}
    and \cite{gorsky_polynomial_2025},
the Hadwiger number increases only polynomially when taking the homomorphism distinguishing closure.
\begin{corollary}\label{cor:hadwiger-closure}
    There exists a constant $\alpha \geq 1$ such that, for every  $t \geq 1$ and every $K_t$-minor-free graph class $\mathcal{F}$, it holds that $\cl(\mathcal{F})$ excludes $K_{t^\alpha}$ as a minor.
\end{corollary}
Whether $\alpha = 1$ can be taken, remains open; although this cannot be proven using oddomorphisms only \cite{kristjansson_oddomorphisms_2026}.
In other words, is the class of $K_t$-minor-free graphs homomorphism distinguishing closed (this is open for $t \geq 6$ \cite{neuen_distinguishing_2026})?

\subsection*{AI Declaration}
This manuscript is the result of continuous discussions with LLMs.
Prompted with the authors' previous work \cite{roberson_oddomorphisms_2022,neuen_distinguishing_2026} and given a sketch of the proof strategy centred around boundary words of vortex-planar pictures, Claude Fable~5 found the group-theoretic criterion in \cref{sec:groups}.
Asked to generalise this criterion to pictures with multiple vortices, it gave the reduction in \cref{sec:structure}.
The boundary charge argument (\cref{sec:separation,sec:reduction}) was found by GPT-6 Astra prompted with the intuition that odd vertices cannot occur in the planar part of a vortex-planar picture.
GPT-5.5 Thinking found the Hanani--Tutte-based proof of \cref{thm:planarity}.
We have rewritten all LLM output, streamlined the presentation, and simplified the arguments.
An earlier draft of this manuscript was published on Zenodo \cite{kristjansson_2026_23370177}. \section{Preliminaries}
\label{sec:preliminaries}

All graphs are finite, undirected, loopless, and without multiple edges.
A subgraph of $F$ is \emph{spanning} if it has vertex set $V(F)$.
Subgraphs are \emph{disjoint} if they are vertex-disjoint. 
For a vertex $v \in V(G)$, let $N_G(v) \subseteq V(G)$ be the set of
vertices adjacent to $v$ in $G$. 
For a set $U \subseteq V(G)$, write $G[U]$ for the subgraph of $G$ induced by $U$. 

A \emph{homomorphism} $h\colon F \to G$
is a map from $V(F)$ to $V(G)$ sending every edge of $F$ to an edge of $G$, i.e., $uv \in E(F) \implies
h(u)h(v) \in E(G)$.
We write $\hom(F, G)$ for the number of homomorphisms from $F$ to $G$.

\subsection{Oddomorphisms}

\begin{figure}
    	\centering
    	
    	\tikzset{vertex/.style={draw,circle,fill=lipicsBulletGray,line width=1pt, inner sep=2.5},
    		odd/.style={vertex ,fill=lipicsGray,line width=1.5pt},
    		even/.style={vertex, fill=none, line width=1.5pt},
    		every node/.style={anchor=center}}
    	
    	\begin{tikzpicture}
    		
    		\node [vertex,rectangle] (g1) {};
    		\node [vertex, rectangle, right of=g1, xshift=1cm] (g2) {};
    		\node [vertex, rectangle, right of=g2, xshift=1cm] (g3) {};
    		\node [vertex,rectangle, right of=g3, xshift=1cm] (g4) {};
    		\node [vertex,rectangle, right of=g4, xshift=1cm] (g5) {};
    		
    		\draw [thick] (g1) -- (g2) -- (g3) -- (g4) -- (g5);

    		\node [odd, above of=g1, yshift=2.5cm] (f1) {}; 
    		\node [even, above of=g2, yshift=3cm] (f2)  {}; 
    		\node [even, above of=g1, yshift=1.5cm] (f3) {}; 
    		\node [even, above of=g2, yshift=2cm] (f4) {};
    		\node [even, above of=g1, yshift=.5cm] (f5) {}; 
    		\node [odd, above of=g2, yshift=1cm] (f6) {};
    		
    		\draw [ thick] (f1) -- (f2) -- (f3) -- (f4) -- (f5) -- (f6);
    		
    		\node [even, above of=g3, yshift=1.5cm] (f7) {};
    		
    		\node [odd, above of=g3, yshift=2.5cm] (f9) {};
    		\draw [ thick] (f6) -- (f7) -- (f4) -- (f9);
    		\node [even, above of=g4, yshift=2cm] (f8) {};
    		\draw [ thick] (f7) -- (f8) -- (f9);
    		
    		\node [odd, above of=g4, yshift=1cm] (f10) {};
    		
    		\draw [thick] (f7) -- (f10);
    		
    		\node [odd, above of=g5, yshift=2cm] (f11) {};
    		\node [odd, above of=g5, yshift=1cm] (f12) {};
    		\node [odd, above of=g5, yshift=0] (f13) {};
    		
    		\draw [thick] (f10) -- (f11);
    		\draw [thick] (f10) -- (f12);
    		\draw [thick] (f10) -- (f13);
    		
    		\draw [dashed, thin] (f1) -- (f3) -- (f5) edge [->] (g1);
    		\draw [dashed, thin] (f2) -- (f4) -- (f6) edge [->] (g2);
    		\draw [dashed, thin] (f9) -- (f7) edge [->] (g3);
    		\draw [dashed, thin] (f8) -- (f10) edge [->] (g4);
    		\draw [dashed, thin] (f11) -- (f12) -- (f13) edge [->] (g5);
    	\end{tikzpicture}
    	\caption[An oddomorphism]{An oddomorphism (\begin{tikzpicture}
    			\node (a) [inner sep=0] {};
    			\node (b) [right of=a,inner sep=0] {};
    			\draw [dashed, thin,->] (a) -- (b);
    		\end{tikzpicture}) to the $5$-vertex path. Even vertices are depicted as~\begin{tikzpicture}
    			\node [even] {};
    		\end{tikzpicture} and odd vertices as \begin{tikzpicture}
    			\node [odd] {};
    		\end{tikzpicture}. Figure reproduced from~\cite{neuen_distinguishing_2026}.}
    	\label{fig:oddomorphism}
    \end{figure}
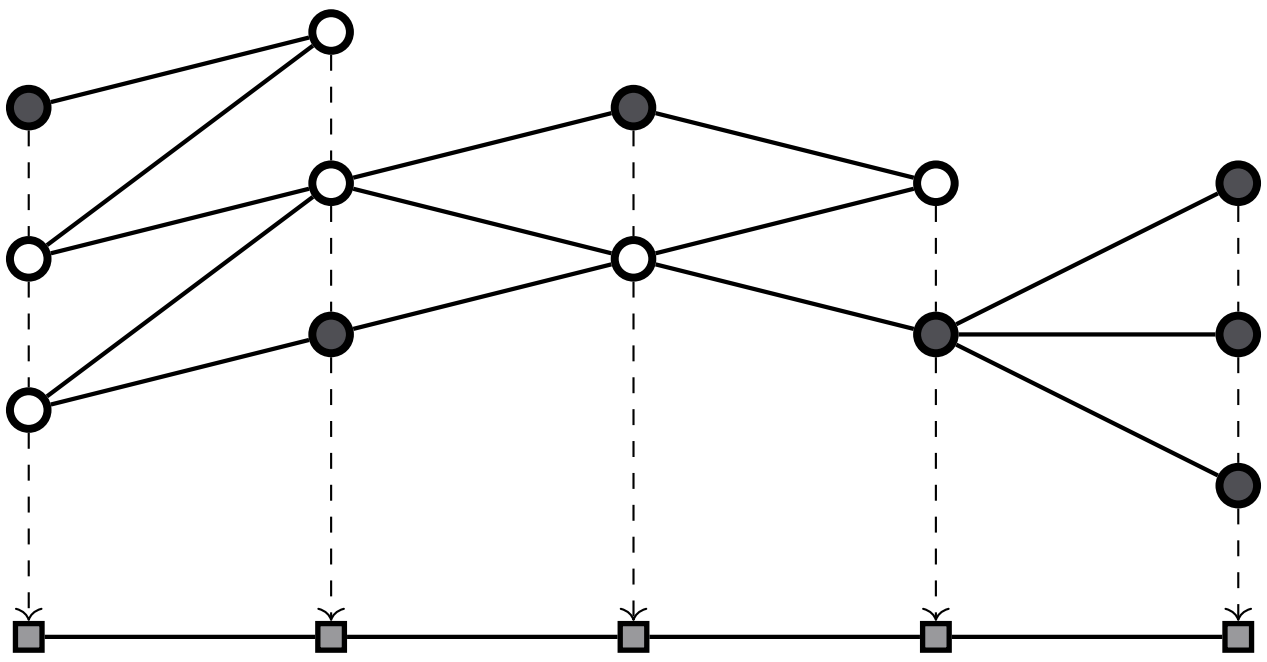

We recall the oddomorphisms of Roberson \cite{roberson_oddomorphisms_2022}.
See \cref{fig:oddomorphism} for an example.

\begin{definition}[{\cite[Definition~3.9]{roberson_oddomorphisms_2022}}] \label{def:oddomorphism}
	Let $F$ and $G$ be graphs and $\phi \colon F\to G$ a homomorphism.
	A vertex $a \in V(F)$ is \emph{odd/even with respect to $\phi$} if $\lvert N_F(a) \cap \phi^{-1}(v) \rvert$ is odd/even for every $v \in N_G(\phi(a))$. Let $p(a) \in \F$ indicate whether $a$ is odd.
	Say $\phi$ is an \emph{oddomorphism} if
	\begin{enumerate}
		\item every vertex of $F$ is even or odd with respect to $\phi$,
		\item for every $v\in V(G)$, the set $\phi^{-1}(v)$ contains an odd number of odd vertices -- that is,
        \begin{equation}
         \sum_{a\in\varphi^{-1}(v)}p(a)=1
               \quad \text{for all }v\in V(G)\label{eq:fibre}
         \end{equation}
	\end{enumerate}
    (here and below, all sums of parities are in $\F$).
	The homomorphism~$\phi \colon F\to G$ is a \emph{weak oddomorphism} if there is a subgraph $F'$ of $F$ such that $\phi|_{F'}$ is an oddomorphism from $F'$ to~$G$.
\end{definition}

We denote oddomorphisms by $\phi \colon F \oddto G$.
The sets $\phi^{-1}(v)$ for $v \in V(G)$ are the \emph{fibres} of $\phi$.
The identity map is an oddomorphism.
The following lemma collects some useful properties of oddomorphisms.

\begin{lemma}[{\cite[Lemma~5.2 and Theorem~3.13]{roberson_oddomorphisms_2022}}]
        \label{lem:oddo-minors}
        Let $\phi \colon F \oddto G$ be an oddomorphism.
        \begin{enumerate}[label = (\alph*)]
            \item\label{item:oddo-minors-1} For a subgraph $G'$ of $G$,
                    let $F'$ be the subgraph of $F$ with vertices $a \in V(F)$ and edges $bc \in E(F)$ with $\phi(a) \in V(G')$ and $\phi(b)\phi(c) \in E(G')$, respectively.
                    Then
                    the induced map $\phi|_{F'} \colon F' \oddto G'$ is an oddomorphism.
            \item\label{item:oddo-minors-2} For every connected subgraph $G'$ of $G$,
                    there exists a connected subgraph $F'$ of $F[\phi^{-1}(G')]$ admitting an oddomorphism $F' \oddto G'$.
        \end{enumerate}
    \end{lemma}

For a graph class $\cF$ and a graph $G$, we write $\cF \noto G$ if no graph in $\cF$ admits an oddomorphism to $G$.
By the following observation, we do not need to be concerned with weak oddomorphisms.

\begin{observation}[{\cite[Observation 2.9]{neuen_distinguishing_2026}}]\label{obs:weak}
    Let $\cF$ be a graph class that is closed under deleting edges, and let $G$ be a graph.
    Some graph in $\cF$ admits a weak oddomorphism to $G$ if, and only if, some graph in $\cF$ admits an oddomorphism to $G$.
\end{observation}

We often consider oddomorphisms $\varphi \colon F \oddto K_n$ from $F$ to the complete graph $K_n$.
Such a $\varphi$ is a proper $n$-colouring satisfying the two properties in \cref{def:oddomorphism},
the former of which becomes (again counting in $\F$)
\begin{equation}
 |N_F(v)\cap\varphi^{-1}(j)| = p(v)
       \quad \text{for all } j\ne\varphi(v).\label{eq:vertex}
\end{equation}

\subsection{Surfaces}
\label{sec:vortices}
The following definitions are standard -- see e.g.~\cite{mohar_graphs_2001}.
A \emph{surface} is a compact connected $2$\nobreakdash-manifold, possibly with boundary; it is \emph{closed} if its boundary is empty.
All graph embeddings in surfaces are piecewise linear.
The \emph{Euler characteristic} of a compact polyhedron $P$ of dimension at most two, such as a compact $2$-manifold, a graph, or an arc, is $\chi(P) \coloneqq v - e + f$ for a triangulation of $P$ with $v$ vertices, $e$ edges, and $f$ triangles; it does not depend on the triangulation.
If $P = P_1 \cup P_2$ for subpolyhedra $P_1$ and $P_2$, then 
\begin{equation} \label{eq:characteristic}
    \chi(P) = \chi(P_1) + \chi(P_2) - \chi(P_1 \cap P_2).
\end{equation}
A point, an arc, and a disc have Euler characteristic one; a circle has Euler characteristic zero.

The \emph{Euler genus} of a closed surface $\Sigma$ is $\eg(\Sigma) \coloneqq 2 - \chi(\Sigma)$.
For a compact surface $N$, possibly disconnected and with boundary, let $\eg(N)$ be the sum of the Euler genera of the closed surfaces obtained from the components of $N$ by pasting a disc onto every boundary circle.
We call $N$ \emph{planar} if $\eg(N) = 0$, i.e.\ if every component of $N$ is a sphere with holes.
Pasting a disc onto a boundary circle increases the Euler characteristic by one.
Hence, if $N$ is connected and has $\kappa(N)$ boundary circles, then
\begin{equation} \label{eq:eg-boundary}
    \eg(N) = 2 - \chi(N) - \kappa(N).
\end{equation}

\subsection{Vortices}

\begin{definition}[Linear decomposition] \label{def:linear}
    Let $X$ be a graph and $k \geq 0$.
    A \emph{linear decomposition of $X$ of width $\leq k$} is a pair $(\beta, \tau)$ such that
    \begin{enumerate}
        \item $\beta = (B_1, \dots, B_n)$ is a path decomposition of $X$ of width $\leq k$ -- that is,
            $B_t \subseteq V(X)$ and $|B_t| \leq k+1$ for all $t \in [n]$, every edge of $X$ has both ends in some $B_t$, and 
            $I_u \coloneqq \{t \in [n] \mid u \in B_t\}$ is a non-empty interval for every $u \in V(X)$,
        \item $\tau \colon V(X) \to [n]$ is injective and $u \in B_{\tau(u)}$ for every $u \in V(X)$.
    \end{enumerate}
    The map $\tau$ induces a linear order on $V(X)$ and, by closing it up, a cyclic order.
\end{definition}

Societies, vortices, and their linear decompositions are due to Robertson and Seymour \cite{robertson_disjoint_1990,robertson_taming_1999,robertson_graph_2003};
we follow the formulation of \cite[Section~3]{thilikos_killing_2022} except that we do not require the bags to be in bijection with the society (that is, we do not require that $\tau$ be surjective).

\begin{definition}[Drawings with vortices, $\cV_{e,\ell,k}$] \label{def:drawing}
    Let $\Sigma$ be a closed surface and $\ell, k \geq 0$.
    A \emph{drawing of a graph $F$ in $\Sigma$ with $\ell$ vortices of width $\leq k$} consists of
    \begin{enumerate}
        \item pairwise disjoint closed discs $\Delta_1, \dots, \Delta_\ell \subseteq \Sigma$,
        \item pairwise disjoint sets $\Omega_1, \dots, \Omega_\ell \subseteq V(F)$, the \emph{societies}, and a partition of $E(F)$ into sets $E_0, E_1, \dots, E_\ell$ such that, for $1 \leq s \leq \ell$, every edge in $E_s$ has both ends in $\Omega_s$, 
        \item an embedding of the graph $F_0 \coloneqq (V(F), E_0)$ in $\Sigma$ that meets $\Delta_s$ precisely in the points of $\Omega_s$, which lie on the boundary $\bd(\Delta_s)$, for $1 \leq s \leq \ell$,
        \item for every $1 \leq s \leq \ell$, a linear decomposition $(\beta_s, \tau_s)$ of width $\leq k$ of the \emph{vortex} $X_s \coloneqq (\Omega_s, E_s)$ such that the vertices of $\Omega_s$ appear on $\bd(\Delta_s)$ in the cyclic order induced by $\tau_s$.
    \end{enumerate}
    We call $F_0$ the \emph{drawn part} of $F$.
    Write $\cV_{e,\ell,k}$ for the class of all graphs admitting a drawing in a closed surface $\Sigma$ with $\eg(\Sigma) \leq e$ with $\ell$ vortices of width $\leq k$.
\end{definition}

Thus, $\cV_{0,0,k}$ is the class of planar graphs and $\cV_{0,1,k}$ is the class of planar graphs with one vortex of width $\leq k$.
The classes $\cV_{e,\ell,k}$ increase with each of the parameters.
They are closed under taking subgraphs:
when a vertex is deleted, it is removed from its society and from all bags.
This is the reason why \cref{def:linear} does not require $\tau$ to be surjective.

In \cref{sec:reduction,sec:groups,sec:separation}, we use the following special case.
For $k \geq 0$, write $\cV_k$ for the class of graphs that have a \emph{one-vortex witness of width at most $k$}, i.e.\ a drawing in the sphere with one vortex of width $\leq k$ whose bags are in bijection with the society, in the following notation.
A graph $F\in\cV_k$ has a spanning planar subgraph $F_0$ embedded
in the sphere and a closed disk~$\Delta$ meeting $F_0$ precisely in
distinct vertices
\(
                 \Omega=(u_1,\ldots,u_m)
\)
on its boundary, in this cyclic order. Every edge outside $F_0$ has
both ends in $\Omega$. The \emph{vortex}
$F_1=(\Omega,E(F)\setminus E(F_0))$ has a path decomposition
$(B_1,\ldots,B_m)$ with $u_t\in B_t$ and $|B_t|\leq k+1$.
Planar graphs are also included in
$\cV_k$, and $\cV_k \subseteq \cV_{0,1,k}$.
Conversely, padding the empty bags to put the bags in bijection with the society
costs one unit of width.
\begin{lemma}\label{lem:padding}
    For every $k \geq 0$, every graph in $\cV_{0,1,k}$ is obtained from a graph in $\cV_{k+1}$ by deleting isolated vertices.
\end{lemma}

\begin{proof}
    Let $F \in \cV_{0,1,k}$ have a drawing in the sphere with one vortex, disc $\Delta$, and linear decomposition $((B_1, \dots, B_m), \tau)$.
    For every $t \in [m]$ outside the image of $\tau$, add a new isolated vertex $g_t$, place it on $\bd(\Delta)$ between the society vertices $u$ with $\tau(u) < t$ and those with $\tau(u) > t$, put $\tau(g_t) \coloneqq t$, and replace $B_t$ by $B_t \cup \{g_t\}$.
    The bags containing $g_t$ form the interval $\{t\}$, the bags grow by at most one vertex, and $\tau$ becomes a bijection onto $[m]$.
    The resulting graph has a one-vortex witness of width $\leq k+1$, and deleting the vertices $g_t$ recovers $F$.
\end{proof}
 \section{Weak Oddomorphic Images of Planar Graphs are Planar}
\label{sec:planarity}

Roberson \cite[Lemma~8.2]{roberson_oddomorphisms_2022} showed that oddomorphisms preserve planarity.
The proof relies on the characterisation due to Man\v{c}inska and Roberson \cite{mancinska_quantum_2020} of homomorphism indistinguishability over all planar graphs as quantum isomorphism and on a construction of Arkhipov~\cite{arkhipov_extending_2012}.
In this section, we give a short proof via the strong Hanani--Tutte theorem.
The result is used in \cref{sec:reduction}.

\begin{theorem}\label{thm:planarity}
    Let $\phi \colon F \oddto G$ be an oddomorphism.
    If $F$ is planar, then so is $G$.
\end{theorem}

Two edges of a graph $G$ are \emph{independent} if they have no common end.
The \emph{Hanani--Tutte system} of a drawing of $G$
has a variable $x_{v,e} \in \F$ for every vertex $v$ and every edge $e$ not incident with $v$, 
and the equations
\begin{equation}\label{eq:hanani-tutte}
    \sum_{v \in e} x_{v,f} + \sum_{v \in f} x_{v,e} = \chi(e, f)
    \qquad \text{for } e, f \in E(G) \text{ independent},
\end{equation}
where $\chi(e,f) \in \F$ is the parity of the number of crossings of $e$ and $f$ in the drawing.

\begin{theorem}[Strong Hanani--Tutte theorem {\cite{chojnacki_uber_1934,tutte_toward_1970}}, see {\cite[Lemma 3.3]{schaefer_toward_2013}}]\label{thm:hanani-tutte}
    A graph $G$ is planar if, and only if, the Hanani--Tutte system of $G$ has a solution, for one or, 
    equivalently, for every drawing of $G$.
\end{theorem}
\cref{thm:hanani-tutte} is equivalent to the formulation stating that
$G$ is planar if and only if it has a drawing in which every two independent edges cross an even number of 
times, that is, if its $\F$-genus is zero (see \cite{schaefer_toward_2013}).

\begin{proof}[Proof of \cref{thm:planarity}]
    Fix a linear order $<$ on $V(G)$, and 
    a linear order $\prec$ on $V(F)$ such that $a \prec b$ whenever $\phi(a) < \phi(b)$.
    Consider a drawing of $G$ with the vertices on a
    circle in the order $<$ and the edges as straight chords, and a similar drawing of $F$ with
    respect to $\prec$. Let $\chi_<$ and $\chi_{\prec}$ be the crossing functions from \eqref{eq:hanani-tutte}
    for these drawings;
    for independent edges $e = uv$ and $f = u'v'$ of $G$, it holds that $\chi_<(e, f)$ is $1$
    if exactly one of $u'$ and $v'$ lies between $u$ and $v$ with respect to $<$, and is $0$ otherwise
    (similar for $\chi_\prec$).
    By \cref{thm:hanani-tutte}, the Hanani--Tutte system of $F$ has a solution $x$ with respect to this drawing.

    Write $p(a) \in \F$ for $a \in V(F)$  for the $\phi$-parity of~$a$.
    For an edge $e = uv$ of $G$, let $F_e$ be the set of edges of $F$ between $\phi^{-1}(u)$ and $\phi^{-1}(v)$.
    We count edges in $\F$ throughout the calculation below.
    A vertex $a \in \phi^{-1}(u)$ is an end of $|N_F(a) \cap \phi^{-1}(v)| = p(a)$ edges in $F_e$, as $v \in N_G(u)$, and a vertex outside $\phi^{-1}(u) \cup \phi^{-1}(v)$ is an end of no edge in $F_e$.
    The same holds with $u$ and $v$ interchanged.
    Hence, by the fibre condition~\eqref{eq:fibre},
    \begin{equation}\label{eq:Fe-odd}
        |F_e| = \sum_{a \in \phi^{-1}(u)} p(a) = 1.
    \end{equation}

    Let $e = uv$ and $f = u'v'$ be independent edges of $G$, and let $\varepsilon \in F_e$ and $\eta \in F_f$.
    The ends of $\varepsilon$ and $\eta$ lie in the four distinct fibres of $u$, $v$, $u'$, and $v'$.
    In particular, $\varepsilon$ and $\eta$ are independent, and $\chi_\prec(\varepsilon, \eta) = \chi_<(e, f)$ by the choice of $\prec$.
    Applying \eqref{eq:Fe-odd} for $e$ and $f$, summing the equations~\eqref{eq:hanani-tutte} for $F$ over all 
    $\varepsilon \in F_e$ and $\eta \in F_f$, and finally counting, 
    for every vertex $a$, the edges in $F_e$ or $F_f$ ending in $a$, we obtain
    \begin{align*}
        \chi_<(e, f)
        &= |F_e|\,|F_f|\,\chi_<(e, f) \\
        &= \sum_{\varepsilon \in F_e} \sum_{\eta \in F_f} \chi_{\prec}(\varepsilon, \eta) \\
        &= \sum_{\varepsilon \in F_e} \sum_{\eta \in F_f} \left( \sum_{a \in \varepsilon} x_{a,\eta} + \sum_{a \in \eta} x_{a,\varepsilon} \right) 
        = \sum_{\eta \in F_f} \Bigl(\sum_{\varepsilon \in F_e} \sum_{a \in \varepsilon} x_{a,\eta} \Bigr) 
        + \sum_{\varepsilon \in F_e} \Bigl(\sum_{\eta \in F_f} \sum_{a \in \eta} x_{a,\varepsilon}\Bigr) \\
        &= \sum_{\eta \in F_f} \sum_{a \in \phi^{-1}(u) \cup \phi^{-1}(v)} p(a)\, x_{a,\eta} + \sum_{\varepsilon \in F_e} \sum_{a \in \phi^{-1}(u') \cup \phi^{-1}(v')} p(a)\, x_{a,\varepsilon}.
    \end{align*}
    For a vertex $v$ and an edge $g$ of $G$ not incident with $v$, no vertex of $\phi^{-1}(v)$ is an end of an edge in $F_g$, so
    \[
        y(v, g) \coloneqq \sum_{\eta \in F_g} \sum_{a \in \phi^{-1}(v)} p(a)\, x_{a,\eta}
    \]
    is well defined.
    The computation above reads $\chi_<(e, f) = \sum_{t \in e} y(t, f) + \sum_{t \in f} y(t, e)$.
    Thus, $y$ is a solution of this Hanani--Tutte system of $G$, and $G$ is planar by \cref{thm:hanani-tutte}.
\end{proof}
 \section{Odd Vertices on the Boundary}
\label{sec:reduction}
In \cref{sec:structure}, we will reduce to the case of 
vortex-planar $F \in \cV_k$. In \cref{sec:groups}, we would
like these $F$ to have the property that all odd vertices
with respect to an oddomorphism $\varphi$ are in the society
of the single vortex in $F$. So, in this section, we show how to construct, from any oddomorphism $\varphi$ from a vortex-planar graph $F$ to the complete graph $K_{5q}$, an oddomorphism $\varphi'$ to $K_q$ from some minor $F'$ of $F$ such that every odd vertex of $\varphi'$ is in the society of the vortex in $F'$.

\begin{definition}[$\mathbb{F}_2$-quotient]
    For a graph $F$ and a partition $\pi$ of
    $V(F)$, define
    the \emph{$\mathbb{F}_2$\nobreakdash-quotient} $F/\pi$ of $F$
    by $\pi$ as
    the graph whose vertices are the parts
    of $\pi$, and where two distinct vertices 
    $X \subseteq V(F)$ and $Y \subseteq V(F)$ of $F/\pi$ are
    adjacent if and only if there is an odd number 
    of edges
    between $X$ and $Y$ in $F$. We do not put a loop on vertices in the quotient.
\end{definition}

We will make use of the following which was observed in Section 8 of~\cite{roberson_oddomorphisms_2022}:

\begin{lemma}\label{lem:oddoquotient}
Let $\varphi$ be an oddomorphism from $F$ to $G$ with parity function $p$. Suppose that $\pi = \{\pi_1, \ldots, \pi_k\}$ is a partition of $V(F)$ which is a refinement of the partition into preimages of $\varphi$. Then the map $\hat{\varphi}(\pi_i) = v$ such that $\pi_i \subseteq \varphi^{-1}(v)$ is an oddomorphism from $F/\pi$ to $G$ with parity function $\hat{p}(\pi_i) = \sum_{v \in \pi_i} p(v)$.
\end{lemma}

Using the above we can prove the following:

\begin{lemma}\label{lem:f2-quotient}
    Let $\phi \colon F \oddto K_n$ with parity function~$p$.
    Let $\pi$ be a partition of $V(K_n)$ where each part has odd size and let $\sigma$ be a partition of $V(F)$ that refines the partition of $V(F)$ into preimages of parts of $\pi$ under $\phi$.
    Let $F'$ be the spanning subgraph of $F$ obtained by removing all edges contained in $\phi^{-1}(C)$ for $C$ a part of $\pi$. Then there is an oddomorphism $\phi' \colon F'/\sigma \oddto K_n/\pi$ such that the $\phi'$-parity of a part $B$ of $\sigma$ is $\sum_{v \in B} p(v)$.
\end{lemma}
\begin{proof}
    Let $G$ be the spanning subgraph of $K_n$ obtained by removing all edges contained in a single part of $\pi$, and let $F'$ be as in the lemma statement. Note that the edges removed from $F$ to obtain $F'$ were precisely the edges of $F$ mapped by $\varphi$ to one of the edges we removed from $K_n$. Clearly, the restriction of $\varphi$ to $F'$ is an oddomorphism from $F'$ to $G$ with the same parity function. Additionally, the map $\psi: V(K_n) \to V(K_n/\pi)$ which maps a vertex to the part of $\pi$ that contains it is easily seen to be an oddomorphism from $G$ to $G/\pi = K_n/\pi$ where every vertex has odd parity. It then follows from (the proof of) Lemma~5.1 in~\cite{roberson_oddomorphisms_2022} that $\psi \circ \varphi \colon F' \to K_n/\pi$ is an oddomorphism with the same parity function $p$ as $\varphi$. Finally, we may apply \cref{lem:oddoquotient} to $\psi \circ \varphi$ to obtain the desired oddomorphism $\phi'$ from $F'/\sigma$ to $K_n/\pi$. 
\end{proof}

Now we are able to prove the main result of this section.

\begin{theorem}
\label{thm:boundary}
Let $q\geq2$ and $k\geq0$. Suppose that a graph $F$ has a one-vortex witness of width $\leq k$ with boundary~$\Omega$ and admits an oddomorphism to $K_{5q}$.
Then $F$ has a minor $F'$ with a one-vortex witness having the same boundary vertices, boundary order, bags, and width.
The minor $F'$ admits an
oddomorphism
\[
                         \varphi'\colon F'\oddto K_q
\]
for which all of the odd vertices lie on the boundary of the vortex.
\end{theorem}

\begin{proof}
Let $\varphi\colon F\oddto K_{5q}$ have parity function $p$.
Partition the vertices of $K_{5q}$ into sets $A_1,\ldots,A_q$ of size five.
We first show that, for each $A_a$, any connected component $C$ of
$F_0[\varphi^{-1}(A_a)]$ disjoint from $\Omega$ satisfies
\begin{equation}\label{eq:component}
                \sum_{v\in V(C)}p(v)=0.
\end{equation}
Towards this, note that the connected component $C$ is planar, since it is contained in $F_0$ which is planar. Now by \cref{lem:oddo-minors} the restriction of $\phi$ to $\phi^{-1}(A_a)$ is an oddomorphism to the $K_5$ induced by $A_a$. It follows that the restriction of $\phi$ to $C$ satisfies all the conditions of being an oddomorphism other than perhaps each fibre containing an odd number of odd vertices. In fact this condition cannot hold since then we would have an oddomorphism from a planar graph to $K_5$ which is non-planar, contradicting \cref{thm:planarity}. By connectedness, the parity of the number of odd vertices in each fibre of $\phi|_C$ is constant, and therefore each fibre contains an even number of odd vertices, and thus $C$ contains an even number of odd vertices in total. Since the parity of vertices of $C$ with respect to $\phi_C$ is the same as their parity with respect to~$\phi$, \cref{eq:component} follows.

Now for every $a$, make the following contractions in each connected
component $C$ of $F_0[\varphi^{-1}(A_a)]$.
If $C$ avoids $\Omega$, contract a spanning tree of $C$ to one
interior vertex. If $C$ meets $\Omega$, choose a spanning forest of
$C$ whose trees each contain exactly one vertex of $C\cap\Omega$,
and contract each tree to that vertex. Such a forest can be obtained
by starting a tree at every vertex of $C\cap\Omega$ and repeatedly
adding an unassigned vertex along an edge to an existing tree.
Connectedness ensures that this process includes every vertex.

These contractions take place entirely in the planar part. Each
contracted tree contains at most one boundary vertex, so it can be
shrunk in the embedding while keeping all boundary vertices distinct
and in the same order. No vortex edge is contracted, and its two
ends remain the same boundary vertices. Let $\hat{F}$ denote the minor of $F$ obtained through these contractions.

Now let $U_x$ be the set of original vertices contracted to a new vertex $x$, and let $\sigma = \{U_x : x \in V(\hat{F})\}$ which is a partition of $V(F)$. Let $\tilde{F}$ be the spanning subgraph of $F$ obtained by deleting edges contained in $\phi^{-1}(A_a)$ for every $a \in[q]$. Then $F' \coloneqq \tilde{F}/\sigma$ is clearly a spanning subgraph of $\hat{F}$ and thus a minor of $F$. Note that each $U_x$ is contained in $\varphi^{-1}(A_a)$ for some $a \in [q]$. Thus, if $\pi$ is the partition of $K_{5q}$ into the $A_a$'s, then, by \cref{lem:f2-quotient}, there is an oddomorphism $\phi'\colon F' \oddto K_{5q}/\pi \cong K_q$ such that the parity of $x$ is $\sum_{v \in U_x} p(v)$. By \cref{eq:component}, we have that every $x$ not in the boundary of $F'$ has even parity, and thus we are done.
\end{proof}

 \section{From Vortices to Commutators via Boundary Words}
\label{sec:groups}

\subsection{Even pictures}
In this section, we construct, for every $n$ and $k$, a group $\Gamma_n$ and a subgroup
$L_{n,k}$ of $\Gamma_n \times \F^n$ such that the existence of an oddomorphism to $K_n$ from any graph with a
one-vortex witness of width at most $k$ (with all odd vertices on the boundary, as provided by \cref{thm:boundary}) necessarily implies that $L_{n,k}$ contains
a certain distinguished element of $\Gamma_n \times \F^n$.
While everything in this section is specialized
to host graph $K_n$, most of the results readily extend to other host graphs.
The group $\Gamma_n$ is inspired by the \emph{solution group} of a linear system game, as studied in
the theory of quantum non-local games
\cite{cleve_characterization_2014,cleve_perfect_2017,slofstra_tsirelson_2020}.
The planar \emph{pictures} used by Slofstra~\cite{slofstra_tsirelson_2020}
to study these solution groups will
form our bridge between oddomorphisms and group theory.
Our definition is a slightly simplified version of \cite[Definition 6.1]{slofstra_tsirelson_2020};
informally, a planar picture is a loopless plane multigraph embedded in a
closed disk, along with non-intersecting dangling edges
between vertices on the outer face and the boundary of the disk.
\begin{definition}[planar picture]
    A \emph{planar picture} is a triple $(V,E,\disk)$,
    where $\disk$ is a closed disk, $V$ is a finite set of points in the interior of $\disk$,
    and $E$ is a finite set of simple (that is, non-self-intersecting) arcs in $\disk$ such that,
    for every $e \in E$,
    \begin{itemize}
        \item Either the two endpoints of $e$ are distinct points in $V$,
            or one endpoint of $e$ lies in $V$ and the other lies on the boundary of $\disk$
            (the latter is called a \emph{dangling edge}),
        \item No point on the boundary of $\disk$ belongs to more than one $e \in E$, and
        \item No interior point of any $e \in E$ belongs to $V$ or any other $e' \in E$.
    \end{itemize}
    A planar picture is \emph{closed} if it does not contain dangling edges.
\end{definition}
We will decorate the edges of a planar picture with elements of the promised group $\Gamma_n$, which is
the following finitely presented group.
Fix $n\geq2$ and for each edge $e$ of $K_n$, introduce a generator
$x_e$, writing $x_{ij}=x_{\{i,j\}}=x_{ji}$. Define
\begin{equation}\label{eq:R}
 \Gamma_n=\left\langle x_e \ \text{for} \ e \in E(K_n) \ \middle| \
 x_e^2=1,~[x_e,x_f]=1\text{ whenever }e\cap f\ne\varnothing
 \right\rangle.
\end{equation}
Here and below $[g,h]=ghg^{-1}h^{-1}$ is the \emph{commutator} of $g$ and $h$, so, for each
vertex $i \in [n]$ of $K_n$, the generators corresponding to the edges incident to $i$ commute in $\Gamma_n$.
In the study of combinatorial group theory, van Kampen~\cite{van_kampen_lemmas_1933}
constructed planar diagrams from finitely presented groups by assigning a group generator
to each edge so that the word around each face is one of the group's defining relations.
Following Slofstra~\cite{slofstra_tsirelson_2020}, we consider the planar duals of these
diagrams in the form of decorated planar pictures, although we allow the words around
vertices to be any relation that holds in $\Gamma_n$.
\begin{definition}[even $\Gamma_n$-picture]
Let $n\geq 2$.
An \emph{even} $\Gamma_n$-\emph{picture} $D = ((V(D),E(D),\disk),\psi,\lambda)$ is a planar picture
$(V(D),E(D),\disk)$ along with assignments
$\psi: V(D) \to [n]$ and $\lambda: E(D) \to \{x_e: e \in E(K_n)\}$ such that
\begin{enumerate}[label=\textup{(D\arabic*)}]
\item\label{it:D1} If $u \in V(D)$ and $e \in E(D)$ are incident in $D$, then $\psi(u)$ and (the edge
    indexing) $\lambda(e)$ are incident in $K_n$.
\item\label{it:D2} For every $u \in V(D)$, the product $\prod_{e \ni u} \lambda(e) = 1$ in $\Gamma_n$.
\end{enumerate}
\end{definition}
Note that the product in \cref{it:D2} is well-defined, as it follows from \cref{it:D1} and the definition
of $\Gamma_n$ that $\lambda(e)$ and $\lambda(e')$ commute if $e$ and $e'$ are incident.

The restrictions \cref{it:D1} and \cref{it:D2} on an even $\Gamma_n$-picture are designed to be satisfied
by labels provided by a homomorphism from the planar graph underlying $D$ to $K_n$ in which all
vertices are even, as the following proposition shows. Recall that $p(u) \in \mathbb{F}_2$ is the parity of
an odd/even vertex $u$ with respect to a homomorphism $\varphi$.
\begin{proposition} \label{prop:even_picture}
Let $n \geq 2$.
    Let $F$ be a planar graph and let
    $\varphi\colon F \to K_n$ be a homomorphism for which all vertices of $F$ are odd or even. 
    View a plane embedding of $F$ as a closed planar picture $D_F$
    and define $\lambda(e) \coloneqq x_{\varphi(u)\varphi(v)}$ for $e = uv \in E(F)$.
    For $i \in [n]$, define
    \[
        s_i=\prod_{j\ne i}x_{ij} \in \Gamma_n.
    \]
    Then the product of labels of the edges incident to $u \in V(F)$ is
    \[
        \prod_{e \ni u} \lambda(e) = s_{\varphi(u)}^{p(u)}.
    \]
    In particular, $(D_F,\varphi,\lambda)$ is an even $\Gamma_n$-picture if and only if
    every vertex of $F$ is even with respect to $\varphi$.
\end{proposition}
\begin{proof}
    The assignments $\psi \coloneqq \varphi$ and $\lambda$ satisfy \cref{it:D1} by definition.
    For $v \in V(D_F)$, the product in \cref{it:D2} is
    \begin{equation} \label{eq:lambda_prod}
        \prod_{e \ni u} \lambda(e) = \prod_{v \in N_F(u)} x_{\varphi(u)\varphi(v)}
    = \prod_{j \neq \varphi(u)} x_{\varphi(u)j}^{|N_F(u) \cap \varphi^{-1}(j)|}
    = s_{\varphi(u)}^{p(u)},
    \end{equation}
    with the final equality due to \eqref{eq:vertex} and
    the fact that each generator is an involution.
    Hence $u$ satisfies \cref{it:D2} if and only if $u$ is even with respect to $\varphi$.
\end{proof}

With the planar part of a one-vortex witness handled, we now consider even $\Gamma_n$-pictures
with dangling edges, which will be identified with vortex edges.
Starting from a point $\beta$ on the boundary of the disk of an even $\Gamma_n$-picture $D$ with
$r$ dangling edges, traverse
the boundary counterclockwise and let $e_1,\ldots,e_r$ be the ordered list of encountered
dangling edges. Then let
$\partial_\beta D= \lambda(e_1)\cdots \lambda(e_r)\in \Gamma_n$ be the
\emph{boundary word} of $D$ with respect to $\beta$. If $D$ is closed, then its boundary word
is $1 \in \Gamma_n$.
The following result is essentially the `easy' direction of the van Kampen lemma \cite{van_kampen_lemmas_1933}
(see also \cite[Proposition 6.5]{slofstra_tsirelson_2020} for another planar dual reformulation).
We include the proof for completeness.
\begin{lemma}[van Kampen]\label{lem:vK}
For every even $\Gamma_n$-picture $D$ and every boundary point $\beta$,
we have $\partial_\beta D=1 \in \Gamma_n$.
\end{lemma}
\begin{proof}
Changing $\beta$ conjugates $\partial_\beta D$, so we may choose
$\beta$ freely. We induct on $|V(D)|$. If $D$ is empty or closed, then
we are done.
Otherwise, let $e \in E(D)$ be a dangling edge whose endpoints are
$v \in V(D)$ and a point on the boundary of the disk $\disk$ of $D$.
Choose $z \in \Gamma_n$ so that $\partial_\beta D=\lambda(e)z$.
Remove from $\mathbb D$ a
regular neighbourhood $N$ of $e$. Since $N$ is a disk
meeting the boundary of $\mathbb D$ in an arc, $\mathbb D\setminus\inter(N)$ is
again a closed disk. The other edges at $v$ now end at distinct points
on the boundary of $\disk\setminus\inter(N)$
in the rotation order at $v$, giving an even picture $D'$ with one fewer vertex
and $\partial_\beta D'=wz$, where
$w$ is the word of the remaining labels at $v$. By \cref{it:D2}, the original word at $v$
was $w \lambda(e) = 1$, so
$\partial_\beta D' = wz = \lambda(e) z =\partial_\beta D$, and induction gives the claim.
\end{proof}
We remark that, since we allow the word around a vertex in an even picture to be any relation in
$\Gamma_n$ (not merely the defining relations), the
normally `hard' converse direction of the original van Kampen lemma
is trivial in this case.

Our vortex-planar $F$ will have odd vertices with respect to $\varphi$, so the corresponding
$\Gamma_n$\nobreakdash-picture will not be even.
However, we will use \cref{thm:boundary} to move all odd vertices to the vortex boundary, where
the following corollary will handle them.
\begin{corollary} \label{cor:sw_prod}
    Let $n \geq 2$.
    Let $F \in \mathcal{V}_k$ be a vortex-planar graph with boundary $\Omega = (u_1,\ldots,u_m)$
    and $\varphi\colon F \oddto K_n$ such that every
    vertex of $V(F) \setminus \Omega$ is even with respect to $\varphi$. For $t \in [m]$, let
    \[
        W_t \coloneqq \prod_{u_s \in N_{F_1}(u_t)} x_{\varphi(u_s)\varphi(u_t)}
\in \Gamma_n
    \]
    be the product of the labels under $\varphi$ of the vortex edges incident to $u_t$. Then
    \begin{equation} \label{eq:boundary_word}
        \prod_{t=1}^m(s_{\varphi(u_t)}^{p(u_t)}W_t) = 1 \in \Gamma_n.
    \end{equation}
\end{corollary}
\begin{proof}
Recall that the planar part $F_0$ of $F$ is embedded in the sphere and $\Omega$
lies on the boundary of a closed disk $\Delta$ that otherwise does not intersect
$F_0$. Since $\Delta$ is path-connected, we may also embed each vortex edge $u_au_b \in E(F_1)$
in $\Delta$ so that it intersects $\bd(\Delta)$ only at $u_a,u_b \in \Omega$. See \cref{fig:boundary-vortex}. 
The embedded vortex edges may intersect each other; however, since the points in $\Omega$
are distinct, we may choose a closed disk $\disk$ containing $F_0$ and $\Omega$ such that
no vortex edges intersect in $\disk$ (other than at their common endpoints in $\Omega$)
but $\disk$ contains segments
of each vortex edge, each incident to a vertex of $\Omega$ on one end and the boundary
of $\disk$ on the other. Thus we may view $F_0$, along with these segments of vortex
edges (as dangling edges) and the disk $\disk$, as a planar picture.

\begin{figure}[ht!]
    \centering
    \begin{tikzpicture}[
    scale=0.75,
    vertex/.style={circle,draw,thick,inner sep=1.2pt,minimum size=6.5mm,font=\small},
    inner vertex/.style={circle,draw,thick,minimum size=3.5mm,inner sep=0pt},
    fib1/.style={draw=green!50!black,fill=green!50!black!30},
    fib2/.style={draw=red!80!black,fill=red!30},
    fib3/.style={draw=blue!80!black,fill=blue!25},
    dummy/.style={brown,thick},
    dummy label/.style={brown,font=\scriptsize,inner sep=1pt},
]

\def\rD{3}
\def\rdisk{4.2}

\fill[gray!12] (0,0) circle (\rdisk);
\draw[dashed] (0,0) circle (\rdisk);
\draw[dashed] (0,0) circle (\rD);

\node at (-5.6,0) {$\Delta \setminus \mathbb{D}$};
\node at (0,1.5) {$\mathbb{D}$};
\node[font=\small] at (270:3.6) {$\Delta \cap \mathbb{D}$};
\node[font=\small] at (90:2.65) {$\bd(\Delta)$};
\node[font=\small] at (90:3.8) {$\bd(\mathbb{D})$};

\node[vertex,fib1] (u1) at (180:\rD) {$u_1$};
\node[vertex,fib2] (u2) at (235:\rD) {$u_2$};
\node[vertex,fib3] (u3) at (305:\rD) {$u_3$};
\node[vertex,fib1] (u4) at (0:\rD)   {$u_4$};
\node[vertex,fib3] (u5) at (55:\rD)  {$u_5$};
\node[vertex,fib2] (u6) at (120:\rD) {$u_6$};

\node[inner vertex,fib3] (b) at (-1.3,0.9) {};
\node[inner vertex,fib2] (r) at (0.9,-0.4) {};
\node[inner vertex,fib1] (g) at (-0.4,-1.4) {};
\foreach \p/\q/\lab in {u1/b/13, b/u4/13, b/u2/23, b/r/23, r/u4/12, r/g/12, g/u2/12, r/u3/23} {
  \draw[thick] (\p) -- (\q) node[midway,fill=gray!12,inner sep=0.5pt,font=\scriptsize] {$x_{\lab}$};
}

\foreach \a/\ta/\b/\tb/\ea/\eb/\rho/\lab in {u1/180/u2/235/200/222/5.0/12, u1/180/u3/305/190/292/6.2/13,
                                             u2/235/u4/360/248/350/5.4/12, u4/0/u5/55/10/42/5.0/13,
                                             u5/55/u6/120/68/105/5.2/23, u6/120/u1/180/132/168/5.0/12} {
  \pgfmathsetmacro{\m}{(\ea+\eb)/2}
\pgfmathsetmacro{\da}{atan2(\rdisk*sin(\ea)-\rD*sin(\ta), \rdisk*cos(\ea)-\rD*cos(\ta))}
  \pgfmathsetmacro{\db}{atan2(\rdisk*sin(\eb)-\rD*sin(\tb), \rdisk*cos(\eb)-\rD*cos(\tb))}
  \draw[thick] (\a) -- (\ea:\rdisk)
    to[out=\da, in=\m-90] (\m:\rho) node[fill=white,inner sep=0.5pt,font=\scriptsize] {$x_{\lab}$}
    to[out=\m+90, in=\db] (\eb:\rdisk) -- (\b);
}

\foreach \u/\e/\lab in {u2/230/12, u2/239/23, u3/302/23, u3/312/13,
                        u5/50/23, u5/59/13, u6/114/23, u6/123/12} {
  \draw[dummy] (\u) -- (\e:\rdisk);
  \node[dummy label,anchor=\e+180] at (\e:\rdisk+0.05) {$x_{\lab}$};
}
\end{tikzpicture}
     \caption{An example of the proof of \cref{cor:sw_prod} for a homomorphism from the displayed graph $G$ to
    $K_3$, with $\Omega = \{u_1,\ldots,u_6\}$ and the fibers over $1,2,3 \in V(K_3)$ colored green, red, and 
    blue, respectively. The shaded disk is $\disk$, and $\Delta$ is a disk in the sphere.
    Boundary vertices $u_2, u_3, u_5$, and $u_6$ are odd, 
    hence have incident dummy dangling edges to $\bd(\disk)$; the other vertices are even.}
    \label{fig:boundary-vortex}
\end{figure}
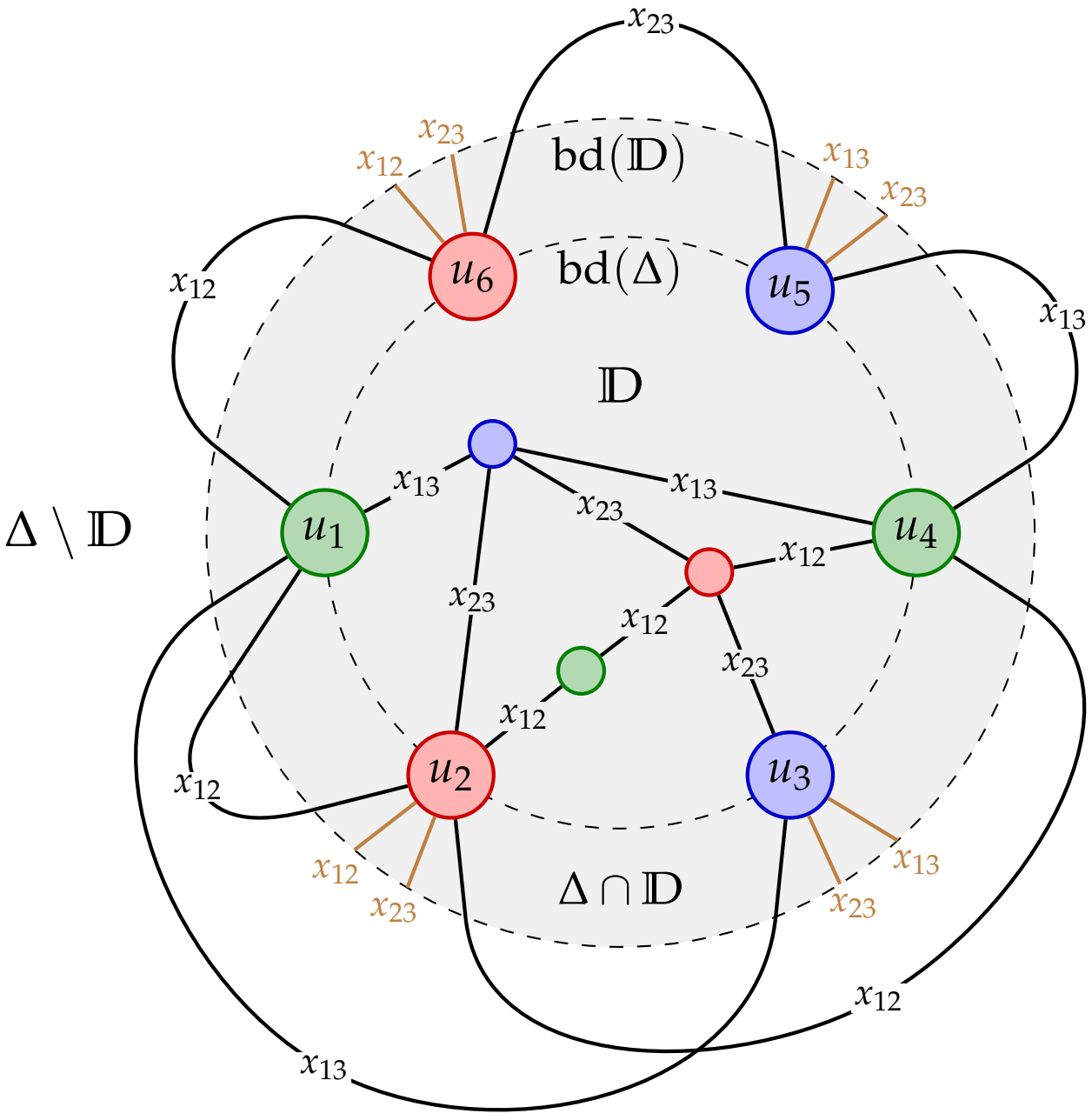

Some vertices in $\Omega$ may be odd, so we attach new dummy dangling edges
to make them effectively even:
If $u_t$ is odd with respect to $\varphi$, then draw a
bundle of $n-1$ pairwise disjoint dangling edges in the annulus $\Delta \cap \disk$
from $u_t$ to $\bd(\disk)$, labelled $x_{\varphi(u_t)j}$ for
$j \neq \varphi(u_t)$. This is possible with the bundles incident to
$u_1,u_2,\dots,u_m$ intersecting $\bd(\disk)$ in this cyclic order (and intersecting no other dangling
edges), because the $u_t$ lie on $\bd(\Delta)$ in this order. Call the resulting planar picture $D$.
Since the labels of all dangling edges incident to a given $u_t$ commute, the placement of the new bundle
at $u_t$ relative to the existing dangling edges at $u_t$ does not matter for computing the boundary word
of $D$, which, when starting from a point $\beta$ between $u_m$ and $u_1$, is exactly the product in
\eqref{eq:boundary_word} (at each $u_t$, the dangling edges
from the vortex contribute $W_t$ and, for odd $u_t$, the new bundle contributes $s_{\varphi(u_t)}$).

Thus, by \cref{lem:vK}, it suffices to show that $D$ is an even $\Gamma_n$-picture.
The labeling of $D$ by $\varphi$ satisfies \cref{it:D1}.
For every even $u \in V(F)$, \cref{prop:even_picture} gives
\[
    \prod_{e \in E(D),~e \ni u} \lambda(e) = \prod_{e \in E(F),~e \ni u} \lambda(e) = 1.
\]
By assumption,
all odd vertices of $F$ are in $\Omega$, and at such odd $u_t$, the new bundle contributes
$s_{\varphi(u_t)}$, so, by \cref{prop:even_picture},
\[
    \prod_{e \in E(D),~e \ni u} \lambda(e) = s_{\varphi(u_t)} \prod_{e \in E(F),~e \ni u} \lambda(e) =
    s_{\varphi(u_t)}^2 = 1.
\]
Thus $D$ satisfies \cref{it:D2}, so it is an even $\Gamma_n$-picture.
\end{proof}
\begin{remark}
    Our involutions $s_i$ -- the product of labels around an odd vertex -- play roughly the role of
    the element $J$ in a solution group \cite{slofstra_tsirelson_2020}.
    However, the $s_i$, unlike $J$, are not necessarily central in
    $\Gamma_n$. As a result, \cref{cor:sw_prod}, unlike the analogous
    \cite[Proposition 7.4]{slofstra_tsirelson_2020}, only applies when the odd vertices lie on the
    outer face, so that we can extract $s_i$ from them by drawing new dangling edges
    to the boundary of $\disk$ without introducing crossings
    (whereas $J$, being central, propagates from any vertex to the boundary).
\end{remark}

\subsection{Local commutators}

For $I\subseteq[n]$, define
\[
    H_I=\langle x_{ij}:i\in I, j \in [n], j \neq i\rangle \leq \Gamma_n
\]
to be the subgroup of $\Gamma_n$ generated by the edges of $K_n$ incident to vertices in $I$.
Observe that $H_{\{i\}}$ (but not necessarily $H_I$ for $|I| \geq 2$) is abelian by definition
of $\Gamma_n$.

For a group $G$ and subgroup $H$ of $G$, let
$[H,H]$ be the subgroup of $G$ generated by the commutators of elements of $H$.
For $k \geq 1$, define the \emph{$k$-local commutator subgroup}
\begin{equation}\label{eq:Lambda}
 \Lambda_{n,k}=
 \left\langle [H_I,H_I]:I\subseteq[n],\ |I|\leq k+1\right\rangle
 \ \leq\ \Gamma_n.
\end{equation}
Note that $\Lambda_{n,k}$ is merely the subgroup generated by
commutator subgroups; we do not take the normal closure. The following simple lemma
is a key step in the translation between depth-$k$ vortices and $k$-local commutators. 
\begin{lemma}[Parity lemma]\label{lem:parity}
Let $H$ be a group and let $y_1,\ldots,y_r\in H$ be involutions such
that every element of $H$ occurs an even number of times in the
sequence $y_1,\ldots,y_r$. Then $y_1y_2\cdots y_r\in[H,H]$.
\end{lemma}
\begin{proof}
By induction on $r$. If $r=0$ the product is $1$. Otherwise some
element occurs at least twice, say $y_a=y_b\eqqcolon y$ with $a<b$. Hence
we may write $y_1y_2\cdots y_r = g_1yg_2yg_3$ for some words $g_1,g_2,g_3 \in H$.
A direct calculation, using $y^2=1$, shows that
\[g_1yg_2yg_3=\left[g_1yg_1^{-1},\ g_1g_2g_1^{-1}\right]\cdot g_1g_2g_3 .\]
The commutator in front lies in $[H,H]$.
The element $g_1g_2g_3$ is the product of the starting sequence with two
$y$ entries removed, in which every element still occurs an even
number of times, so it also lies in $[H,H]$ by induction.
\end{proof}

We also record the following basic fact about linear decompositions (recall \cref{def:drawing}).
\begin{proposition} \label{prop:cut}
    Let $(\Omega = (u_1,\ldots,u_m),E)$ be a vortex with linear decomposition $(B_1,\ldots,B_m)$
    with $u_t \in B_t$ for every $t \in [m]$. Every edge $u_au_b \in E$ with $a \leq t \leq b$ has an
    endpoint in $B_t$.
\end{proposition}
\begin{proof}
    If $t = a$ then $u_a = u_t \in B_t$, and similarly for $t = b$.
    Otherwise, $a < t < b$. There exists a bag $B_{t'}$ containing both
    $u_a$ and $u_b$. If $t' = t$, then again we are done. If $t' < t$, then 
    $u_b$ lies in $B_t'$ and in $B_b$
    with $t' < t < b$, so $u_b\in B_t$ because the bags containing
    $u_b$ form an interval. If $t' > t$, then likewise $u_a\in B_t$.
\end{proof}

Let $e_1,\ldots,e_n$ be the standard basis of $\F^n$, and put
$\mathbf1=e_1+\cdots+e_n$.
Define
\begin{equation}\label{eq:L}
 L_{n,k} \coloneqq \left\langle
    \{ (\lambda,\boldsymbol{0}) \mid \lambda\in\Lambda_{n,k} \} \cup \{
    (s_i,e_i) \mid  i\in[n] \}
 \right\rangle
 \leq \Gamma_n\times\F^n.
\end{equation}
Multiplication in this direct product is
$(g,z)(h,z')=(gh,z+z')$.
The second coordinate will record, for
each colour, the parity of its number of odd boundary vertices.

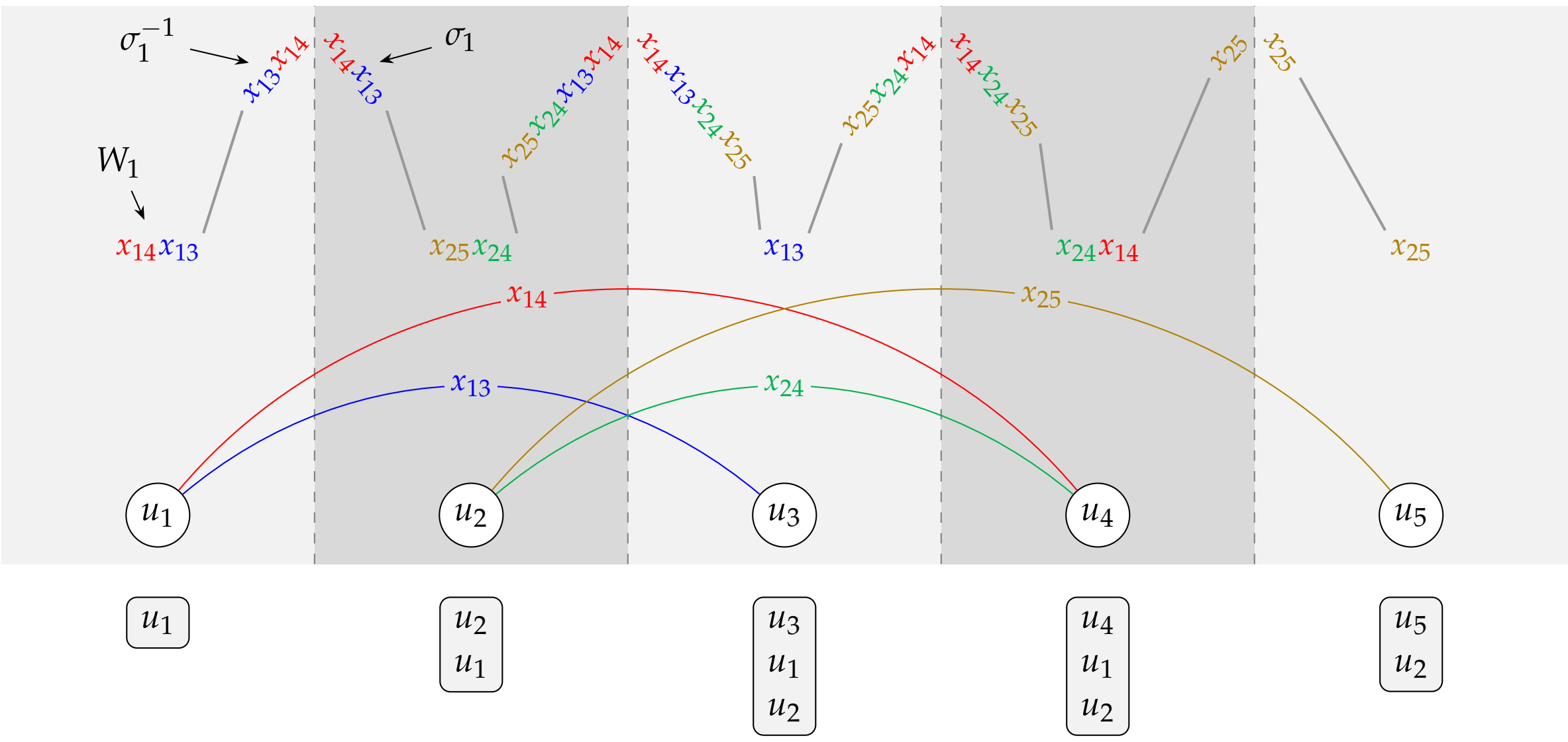
\begin{figure}
    \centering
    \resizebox{\textwidth}{!}{\begin{tikzpicture}[
    vertex/.style={circle,draw,fill=white,inner sep=1.2pt,minimum size=6.5mm,font=\small},
    bag/.style={draw,rounded corners=3pt,fill=gray!10,align=center,inner sep=4pt,font=\small,anchor=north},
]

\def\xs{3.2};
\def\bd{0.5}

\def\ytop{5.2}
\def\ybot{-\bd}

\def\cola{blue}
\def\colb{red}
\definecolor{darkgreen}{rgb}{0.0, 0.7, 0.3}
\definecolor{orange}{rgb}{0.7,0.5,0.0}
\def\colc{darkgreen}
\def\cold{orange}

\foreach \c [count=\i from 0] in {gray!10,gray!30,gray!10,gray!30,gray!10} {
  \fill[\c] ({(\i-0.5)*\xs},\ybot) rectangle ({(\i+0.5)*\xs},\ytop);
}

\foreach \i/\ll/\rl in {
    1/\textcolor{\cola}{x_{13}}\textcolor{\colb}{x_{14}}/\textcolor{\colb}{x_{14}}\textcolor{\cola}{x_{13}},
    2/\textcolor{\cold}{x_{25}}\textcolor{\colc}{x_{24}}\textcolor{\cola}{x_{13}}\textcolor{\colb}{x_{14}}/\textcolor{\colb}{x_{14}}\textcolor{\cola}{x_{13}}\textcolor{\colc}{x_{24}}\textcolor{\cold}{x_{25}},
    3/\textcolor{\cold}{x_{25}}\textcolor{\colc}{x_{24}}\textcolor{\colb}{x_{14}}/\textcolor{\colb}{x_{14}}\textcolor{\colc}{x_{24}}\textcolor{\cold}{x_{25}},
    4/\textcolor{\cold}{x_{25}}/\textcolor{\cold}{x_{25}}
  } {
  \draw[dashed,gray] ({(\i-0.5)*\xs},\ybot) -- ({(\i-0.5)*\xs},\ytop) 
  node[font=\footnotesize, pos=0.97, rotate=50, anchor=east, xshift=-3pt, inner sep=2pt] (l\i) {\textcolor{black}{$\ll$}}
  node[font=\footnotesize, pos=0.97, rotate=-50, anchor=west, xshift=3pt, inner sep=2pt] (r\i) {\textcolor{black}{$\rl$}};
}

\node[vertex] (u1) at (0,0) {$u_1$};
\node[vertex] (u2) at (1*\xs,0) {$u_2$};
\node[vertex] (u3) at (2*\xs,0) {$u_3$};
\node[vertex] (u4) at (3*\xs,0) {$u_4$};
\node[vertex] (u5) at (4*\xs,0) {$u_5$};

\tikzset{edge label/.style={inner sep=1.5pt,font=\footnotesize}}
\draw[color=\cola] (u1) to [bend left=40] node[edge label,pos=0.5,fill=gray!30] {$\textcolor{\cola}{x_{13}}$} (u3);
\draw[color=\colb] (u1) to [bend left=50] node[edge label,pos=0.4,fill=gray!30] {$\textcolor{\colb}{x_{14}}$} (u4);
\draw[color=\colc] (u2) to [bend left=40] node[edge label,pos=0.5,fill=gray!10] {$\textcolor{\colc}{x_{24}}$} (u4);
\draw[color=\cold] (u2) to [bend left=50] node[edge label,pos=0.6,fill=gray!30] {$\textcolor{\cold}{x_{25}}$} (u5);

\node[bag] at ($(u1.south)+(0,-\bd)$) {$u_1$};
\node[bag] at ($(u2.south)+(0,-\bd)$) {$u_2$\\$u_1$};
\node[bag] at ($(u3.south)+(0,-\bd)$) {$u_3$\\$u_1$\\$u_2$};
\node[bag] at ($(u4.south)+(0,-\bd)$) {$u_4$\\$u_1$\\$u_2$};
\node[bag] at ($(u5.south)+(0,-\bd)$) {$u_5$\\$u_2$};

\node[font=\footnotesize] (w1) at ($(u1)+(0,0.52*\ytop)$) {$\textcolor{\colb}{x_{14}}\textcolor{\cola}{x_{13}}$};
\node[font=\footnotesize] (w2) at ($(u2)+(0,0.52*\ytop)$) {$\textcolor{\cold}{x_{25}}\textcolor{\colc}{x_{24}}$};
\node[font=\footnotesize] (w3) at ($(u3)+(0,0.52*\ytop)$) {$\textcolor{\cola}{x_{13}}$};
\node[font=\footnotesize] (w4) at ($(u4)+(0,0.52*\ytop)$) {$\textcolor{\colc}{x_{24}}\textcolor{\colb}{x_{14}}$};
\node[font=\footnotesize] (w5) at ($(u5)+(0,0.52*\ytop)$) {$\textcolor{\cold}{x_{25}}$};

\foreach \i/\sh [evaluate=\i as \j using int(\i+1)] in {1/0pt,2/-6pt,3/0pt,4/0pt} {
  \draw[black!40, thick, shorten >=1pt]
    ($(w\i.north east)+(-3pt,-2pt)$) -- (l\i.west);
  \draw[black!40, thick, shorten <=1pt, shorten >=1pt]
    (r\i.east) -- ($(w\j.north west)+(3pt,-2pt)$);
}
\begin{scope}[font=\small, every path/.style={-{Stealth[length=4pt]}, shorten >=2pt}]
  \node (W1lab) at ($(w1)+(-0.4,0.9)$) {$W_1$};
  \draw (W1lab) -- (w1);
  \node (s1lab) at ($(l1.center)+(-1.3,0.3)$) {$\sigma_1^{-1}$};
  \draw (s1lab) -- (l1);
  \node (s1ilab) at ($(r1.center)+(1.1,0.3)$) {$\sigma_1$};
  \draw (s1ilab) -- (r1);
\end{scope}
\end{tikzpicture}
 }
    \caption{The situation in \cref{cl:slices} for a vortex of width $k = 2$ with boundary vertices $u_1, \dots, u_5$ and
    four vortex edges, whose labels $x_{\varphi(u_a) \varphi(u_b)}$ are abbreviated to $x_{ab}$.
    The bags $B_t$ are shown below the vertices $u_t$.
    The horizontal words are $W_t$ and
    the diagonal words to the left and to the right of the $t$th dashed line are $\sigma_t^{-1}$ and $\sigma_t$.
    Thus the $t$th shaded region contains the word $\kappa_t = \sigma_{t-1} W_t \sigma_t^{-1}$.}
    \label{fig:vortex-to-commutator}
\end{figure}

We now come to the main result of this section, a group-theoretic necessary condition for an
$F \in \cV_k$ to admit an oddomorphism to $K_n$.
\begin{theorem}\label{thm:group-obstruction}\label{eq:obstruction}
Let $k\geq0$ and $n \geq 2$. Suppose that a graph $F$ has a one-vortex witness of
width at most~$k$ and admits an oddomorphism $\varphi\colon F\oddto K_n$ for which all
odd vertices belong to the boundary $\Omega = (u_1,\ldots,u_m)$ of $F$. Then
\begin{equation*}
                         (1,\mathbf1)\in L_{n,k}.
\end{equation*}
\end{theorem}

\begin{proof}

The following situation is illustrated in
\cref{fig:vortex-to-commutator}.
Recall from \cref{cor:sw_prod} that $W_t$ is the product of the labels
of the vortex edges incident to $u_t$.
For $0\leq t\leq m$, let $\sigma_t$ be the product of the labels
$x_{\varphi(u_a) \varphi(u_b)}$ of vortex edges $u_a u_b$ which \emph{cross the cut} between
$u_t$ and $u_{t+1}$ -- that is, satisfy $a\le t<b$ -- ordered by increasing $a$. 
Labels with the same left endpoint commute, so
this product is well defined. We have $\sigma_0=\sigma_m=1$.
By assumption, each bag $B_t$ of the vortex satisfies $|B_t| \leq k+1$.
\begin{claim}\label{cl:slices}
    For all $1 \leq t \leq m$, we have $\sigma_{t-1},\sigma_t \in H_{\varphi(B_t)}$ and
 \(\kappa_t\coloneqq\sigma_{t-1}W_t\sigma_t^{-1} \in[H_{\varphi(B_t)},H_{\varphi(B_t)}]. \)
\end{claim}
\begin{claimproof}
Let $e=u_au_b$ with $a<b$ be any vortex edge. Then the generator $x_{\varphi(u_a) \varphi(u_b)}$ on $e$
appears in $\sigma_{t-1}$ iff $a<t\le b$, appears in $W_t$ iff
$t\in\{a,b\}$, and appears in $\sigma_t^{-1}$ (the reverse of $\sigma_t$) iff $a\le t<b$.
All three cases have $a \leq t \leq b$, so \cref{prop:cut}
asserts that either $u_a \in B_t$ or $u_b \in B_t$, and hence
$x_{\varphi(u_a) \varphi(u_b)} \in H_{\varphi(B_t)}$. Therefore $\sigma_{t-1},W_t,\sigma_t^{-1} \in 
H_{\varphi(B_t)}$, so $\kappa_t \in H_{\varphi(B_t)}$.

For the local commutator assertion, the generator $x_{\varphi(u_a) \varphi(u_b)}$ on $e$ appears
\[[a<t\le b]+[t=a]+[t=b]+[a\le t<b]\]
times in $\kappa_t$; 
this quantity is $2$ if $a \leq t \leq b$ and $0$ otherwise (visually, $e$ either crosses the cuts on both
sides of $u_t$, is incident to $u_t$ and crosses one of these cuts, or neither). Thus every
generator occurs an even number of times in $\kappa_t$, and \cref{lem:parity},
applied to $H=H_{\varphi(B_t)}$, gives the claim.
\end{claimproof}

Since all odd vertices belong to $\Omega$, the condition that $F$ contains an odd number of 
odd vertices in each fiber translates to
\begin{equation}\label{eq:boundary-charge}
        \sum_{t=1}^m p(u_t) e_{\varphi(u_t)}=\mathbf1 \in \F^n.
\end{equation}
Towards applying \cref{cor:sw_prod}, set
\[
     \mu_t\coloneqq \sigma_{t-1}(s_{\varphi(u_t)}^{p(u_t)}W_t)\sigma_t^{-1}.
\]
Then, introducing cancelling factors,
\[
    \mu_t =
    \left(\sigma_{t-1} s_{\varphi(u_t)}^{p(u_t)}\sigma_{t-1}^{-1} s_{\varphi(u_t)}^{-p(u_t)}\right) 
    \left(s_{\varphi(u_t)}^{p(u_t)}\right)
    \left(\sigma_{t-1} W_t \sigma_t^{-1}\right)
    =
    \left[\sigma_{t-1},s_{\varphi(u_t)}^{p(u_t)} \right] s_{\varphi(u_t)}^{p(u_t)}\kappa_t.
\]
Hence, in $\Gamma_n \times \F^n$,
\begin{equation}\label{eq:augmented-slice}
 (\mu_t,p(u_t) e_{\varphi(u_t)})
 =\bigl([\sigma_{t-1},s_{\varphi(u_t)}^{p(u_t)}],\boldsymbol0\bigr)
       (s_{\varphi(u_t)},e_{\varphi(u_t)})^{p(u_t)}(\kappa_t,\boldsymbol0).
\end{equation}
All three factors on the RHS of \eqref{eq:augmented-slice} lie in $L_{n,k}$. The second does by
definition. For the first and third, it follows from \cref{cl:slices} (and the fact that $u_t \in B_t$)
that $[\sigma_{t-1},s_{\varphi(u_t)}^{p(u_t)}]$ and $\kappa_t$ are in $[H_{\varphi(B_t)},H_{\varphi(B_t)}]$,
which is contained in $\Lambda_{n,k}$ because $|\varphi(B_t)| \leq |B_t| \leq k+1$.
Thus $(\mu_t,p(u_t) e_{\varphi(u_t)})\in L_{n,k}$ for every $t$.
Now, taking the product of the factor in \eqref{eq:augmented-slice} for every boundary vertex $u_t$,
telescoping the cut words $\sigma_t$, and applying
\cref{cor:sw_prod} and \eqref{eq:boundary-charge} yields
\begin{equation*}
 L_{n,k} \ni \prod_{t=1}^m(\mu_t,p(u_t) e_{\varphi(u_t)})
 =\left(\prod_{t=1}^m(s_{\varphi(u_t)}^{p(u_t)}W_t),\sum_{t=1}^m p(u_t) e_{\varphi(u_t)}\right)
 =(1,\mathbf1). \qedhere
\end{equation*}
\end{proof}
 \section{Separating the Boundary Charge}
\label{sec:separation}

By \cref{thm:group-obstruction}, an oddomorphism to $K_n$ from a graph with a one-vortex witness of width at most~$k$ whose odd vertices all lie on the boundary yields $(1,\mathbf1) \in L_{n,k}$.
In this section, we show that this membership fails for large $n$, so that no such oddomorphism exists.

\begin{theorem}\label{thm:separation}
For every $k\geq0$ and $n\geq9k+10$,
it holds that
\(
                  (1,\mathbf1)\notin L_{n,k}.
\)
\end{theorem}

We show \cref{thm:separation} by constructing in \eqref{eq:group-action}
a finite permutation group action of $\Gamma_n\times\F^n$ with a point $\xi_0$ fixed by $L_{n,k}$ and moved by $(1,\mathbf1)$.

The idea is as follows (here, we shall use notions from cohomology as metaphors without invoking any formal meaning beyond the scope of this article).
A \emph{$0$-cochain} of $K_n$ is a vertex labelling $a\in\F^n$,
and a \emph{$1$-cochain} is an edge labelling $b\in\F^{E(K_n)}$.
The \emph{coboundary operator} $\delta$ maps $0$-cochains to
$1$-cochains by $(\delta a)_{uv}=a(u)+a(v)$.
A $1$-cochain $b$ is a coboundary if, and only if, the sum of the cochain values of every triangle is even.
We call a $0$-cochain $a$ with $\delta a=b$ a \emph{potential} for $b$.
If it exists, the potential $a$ is determined by $b$ up to adding the constant $0$-cochain $\mathbf1$.
We let the group $\Gamma_n\times\F^n$ act on the set of $1$-cochains $b$ that are almost of this form---in the sense that there are only few vertex-disjoint odd triangles, so that all odd triangles can be destroyed by deleting few vertices---together with one of the two complementary choices of a potential for $b$ on the remaining large set.
Every such cochain carries exactly two points.

Intuitively,
the generator $x_e$ of $\Gamma_n$ changes only the value $b_e$ and keeps the potential unchanged where the old and the new large set overlap.
If the new $1$-cochain is not almost of the above form, then $x_e$ does nothing; this restriction is what makes the relations of $\Gamma_n$ hold.
A $0$-cochain $z\in\F^n$ acts by adding its coboundary $\delta z$ to $b$ and $z$ pointwise to the potential.
In particular, $\mathbf1 \in \F^n$ leaves $b$ unchanged and interchanges the two potentials.
So $(1, \mathbf1)$ moves the point $\xi_0$ consisting of the zero $1$-cochain and the zero potential.
On the other hand, the elements of $L_{n,k}$ cannot see the difference between the two potentials:
a local commutator only changes cochain values on edges with an end in a set $I$ of at most $k+1$ vertices, keeps the potential on the complement of $I$, and returns all values to zero, while a star $s_i$ changes the values on all edges incident with $i$, which is undone by $e_i \in \F^n$.
Hence, $L_{n,k}$ fixes $\xi_0$.

\subsection{The action on cochains}

Throughout this section, fix $k\geq0$ and $n\geq9k+10$ as in \cref{thm:separation}, and put $r=k+1$.
For a $1$-cochain $b\in\F^{E(K_n)}$, call a triangle $uvw$
\emph{odd} if
\[
                         b_{uv}+b_{vw}+b_{wu}=1.
\]
Write $t(b)$ for the set of odd triangles of $b$.
Let $\mathcal B \subseteq \F^{E(K_n)}$ be the set of $1$-cochains with at most $r$
vertex-disjoint odd triangles. For $S\subseteq[n]$, a \emph{potential
for~$b$ on~$S$} is a $0$-cochain $a\colon S\to\F$ whose coboundary
agrees with $b$ on all edges inside $S$:
\begin{equation}\label{eq:partial-potential}
                    b_{uv}=(\delta a)_{uv}=a(u)+a(v)
                    \qquad(u,v\in S,\ u\ne v).
\end{equation}
Such a map exists if, and only if, no odd triangle of $b$ lies
inside~$S$: fix $w\in S$, set $a(w)=0$, and set $a(u)=b_{uw}$ for
$u\in S\setminus\{w\}$; the evenness of every triangle inside $S$
gives~\eqref{eq:partial-potential}. If $S$ is nonempty and $a$ is a
potential for $b$ on $S$, then $a+\mathbf1$ is also a potential for $b$
on $S$. In fact, these are the only two potentials: if $a'$ is any
potential for $b$ on $S$, then $a+a'$
is a potential for $2b=\boldsymbol0$ on $S$. Thus
$(a+a')(u)+(a+a')(v)=0$ for all distinct $u,v\in S$, so $a+a'$ is
constant on $S$. This constant is either $0$ or $1$, and therefore
$a'=a$ or $a'=a+\mathbf1$.

For each $b\in\mathcal B$, we next choose a large set $S_b$ on which
$b$ has a potential. We do this by deleting at most $3r$ vertices
meeting every odd triangle of $b$:
fix a linear order of the triangles of $K_n$. For a set
$\mathcal T$ of triangles, choose triangles from $\mathcal T$ greedily in this
order, keeping a triangle whenever it is disjoint from those chosen
before, and let $D_{\mathcal T}$ be the set of vertices of the chosen
triangles. The chosen family is maximal, so $D_{\mathcal T}$ meets
every triangle in $\mathcal T$. For $b\in\mathcal B$, at most $r$
triangles are chosen from $t(b)$, so $|D_{t(b)}|\leq3r$. Put
\[
 S_b\coloneqq[n]\setminus D_{t(b)}.
\]
No odd triangle of $b$ lies inside $S_b$, so $b$ has exactly two
potentials on $S_b$.

Let
\[
                \mathcal X \coloneqq \{(b,a):b\in\mathcal B,
                                      \ a\text{ a potential for $b$ on $S_b$}\}.
\]
This is the finite set the group $\Gamma_n\times\F^n$ will act on.
We first specify the maps for the generators.

For an edge $e$, write $b^e$ for the $1$-cochain obtained from $b$ by
changing just $b_e$, and put $b^{ef}=(b^e)^f$.

For $(b,a)\in\mathcal X$, set
$$
T_e(b,a)\coloneqq \begin{cases}
(b,a) & \text{if } b^e\notin\mathcal B,\\
(b^e,\Phi_{b^e,b}(a)) & \text{if } b^e\in\mathcal B.
\end{cases}
$$
Here $\Phi_{b^e,b}(a)$ denotes the unique potential for $b^e$ on
$S_{b^e}$ that agrees with $a$ on $S_b\cap S_{b^e}$; its existence
and uniqueness in the second case will follow from
\cref{lem:flip-agreement,lem:transport} below.

For a $0$-cochain $z\in\F^n$, put
\[
 Z_z(b,a)
       =\bigl(b+\delta z,a+z|_{S_b}\bigr).
\]
Replacing $b$ by $b+\delta z$ preserves the parity of every triangle,
so $t(b+\delta z)=t(b)$. Consequently, $b+\delta z\in\mathcal B$
and $S_{b+\delta z}=S_b$. By linearity of $\delta$,
\[
 \delta(a+z|_{S_b})=b|_{S_b}+(\delta z)|_{S_b}
                  =(b+\delta z)|_{S_b},
\]
so $a+z|_{S_b}$ is a potential for $b+\delta z$ on $S_b = S_{b+ \delta z}$.
Thus $Z_z\colon\mathcal X\to\mathcal X$ is well defined.

For $(g,z)\in\Gamma_n\times\F^n$, write
$g=x_{e_1}\cdots x_{e_\ell}$ and set
\begin{equation}\label{eq:group-action}
 (g,z)\cdot\xi\coloneqq
 \bigl(T_{e_1}\circ\cdots\circ T_{e_\ell}\circ Z_z\bigr)(\xi)
 \qquad(\xi\in\mathcal X).
\end{equation}
We next show that $T_e$ is well defined and
that~\eqref{eq:group-action} is independent of the chosen word for $g$
and defines an action of $\Gamma_n\times\F^n$ on $\mathcal X$.

\begin{lemma}\label{lem:flip-agreement}
Let $e,f$ be edges of $K_n$ sharing an endpoint, and let
$b,b'\in\mathcal B$ agree on all edges other than $e$ and $f$. Then
$b$ and $b'$ agree on all edges inside $S_b\cap S_{b'}$.
\end{lemma}

\begin{proof}
Put $W=S_b\cap S_{b'}$, and suppose that $b$ and $b'$ differ on an
edge $g$ inside $W$, say $g=e$. As $|W|\geq n-6r\geq4$, there is a
vertex $x\in W$ that is not an endpoint of $e$ or $f$. The triangle
formed by $e$ and $x$ does not contain $f$, so $b$ and $b'$ differ on
exactly one of its edges, and it has different parities in $b$ and
in $b'$. However, it lies inside $W$, so it is even in both, a
contradiction.
\end{proof}

\begin{lemma}\label{lem:transport}
Let $b,b'\in\mathcal B$ agree on all edges inside $S_b\cap S_{b'}$, and
let $a$ be a potential for $b$ on $S_b$. Then there is a unique
potential $\Phi_{b',b}(a)$ for $b'$ on $S_{b'}$ that agrees with $a$ on
$S_b\cap S_{b'}$. If moreover $b''\in\mathcal B$ agrees with $b'$ on all
edges inside $S_{b'}\cap S_{b''}$ and with $b$ on all edges inside
$S_b\cap S_{b''}$, then
\[
 \Phi_{b'',b'}\circ\Phi_{b',b}=\Phi_{b'',b}.
\]
Moreover, $\Phi_{b,b}=\id$.
\end{lemma}

\begin{proof}
Since $b$ and $b'$ agree on the nonempty intersection $S_b\cap S_{b'}$,
the two potentials $a'$ and $a'+\mathbf1$ for $b'$ on $S_{b'}$
restrict to the two potentials for both $b$ and $b'$ on this
intersection. Exactly one therefore agrees with $a$ there.

For the composition, $|S_b\cap S_{b'}\cap S_{b''}|\geq n-9r>0$,
so choose a vertex $x$ in this intersection.
Both sides map $a$ to a potential for $b''$ on $S_{b''}$ with value
$a(x)$ at $x$. The two potentials for $b''$ on $S_{b''}$ differ at $x$,
so these coincide. The identity $\Phi_{b,b}=\id$ is clear.
\end{proof}

By \cref{lem:flip-agreement}, applied with $f=e$, and
\cref{lem:transport}, the potential $\Phi_{b^e,b}(a)$ exists and is
unique whenever $b^e\in\mathcal B$, so $T_e$ is well defined.

To show that~\eqref{eq:group-action} is independent of the word chosen
for $g$, we must check that applying the defining relations
of $\Gamma_n$ to a word leaves the corresponding composition
of the maps $T_e$ unchanged. By~\eqref{eq:R}, it suffices to prove
\[
 T_e^2=\id_{\mathcal X},
 \qquad
 T_e\circ T_f=T_f\circ T_e
 \quad\text{whenever }e\cap f\ne\varnothing.
\]
For the first identity, $T_e$ fixes $(b,a)$ if
$b^e\notin\mathcal B$. Otherwise, \cref{lem:transport} gives
$\Phi_{b,b^e}\circ\Phi_{b^e,b}=\Phi_{b,b}=\id$,
so applying $T_e$ twice returns $(b,a)$.
The second identity is proved in the following lemma.

\begin{lemma}\label{lem:incident-flips}
If distinct edges $e,f$ of $K_n$ share an endpoint, then $T_eT_f=T_fT_e$.
\end{lemma}

\begin{proof}
We need to show that the following square commutes:
\begin{equation}\label{eq:flip-square}
\begin{tikzpicture}[baseline=(current bounding box.center),>=Stealth]
 \node (b)   at (0,0)    {$\mathcal X$};
 \node (be)  at (3,0)    {$\mathcal X$};
 \node (bf)  at (0,-1.5) {$\mathcal X$};
 \node (bef) at (3,-1.5) {$\mathcal X$};
 \draw[<->] (b) -- node[above] {$T_e$} (be);
 \draw[<->] (bf) -- node[below] {$T_e$} (bef);
 \draw[<->] (b) -- node[left] {$T_f$} (bf);
 \draw[<->] (be) -- node[right] {$T_f$} (bef);
\end{tikzpicture}
\end{equation}
Fix $b\in\mathcal B$, and consider the four $1$-cochains
$b,b^e,b^f,b^{ef}$. It cannot be the case that exactly three of them
belong to $\mathcal B$. Indeed, suppose one of them contains
$r+1$ vertex-disjoint odd triangles, and fix such a family. Since
$e,f$ share an endpoint, at most one triangle of the family contains
$e$ or $f$. If this triangle contains exactly one of $e$ and $f$,
changing the other edge keeps every triangle of the family odd.
Otherwise, changing both edges does so. Either way, a second of the
four $1$-cochains lies outside $\mathcal B$.

For $c\in\mathcal B$, write $\mathcal X_c$
for the two points of $\mathcal X$ with first coordinate $c$.

Suppose first that all four of the cochains $b,b^e,b^f,b^{ef}$ belong to $\mathcal B$. Any two of them
agree on all edges other than $e$ and $f$, so by
\cref{lem:flip-agreement}, any two cochains
$c,c'\in\{b,b^e,b^f,b^{ef}\}$ agree on all edges inside
$S_c\cap S_{c'}$. By \cref{lem:transport}, both
$T_fT_e$ and $T_eT_f$ send $(b,a)$ to
$(b^{ef},\Phi_{b^{ef},b}(a))$.

Now assume that exactly two of the cochains belong to $\mathcal B$,
and call them $c,c'$. If $c'=c^e$, then $T_e$ interchanges
$\mathcal X_c$ and $\mathcal X_{c'}$, while $T_f$ fixes both pointwise.
Thus both $T_fT_e$ and $T_eT_f$ send $(b,a)$ to $T_e(b,a)$.
The case $c'=c^f$ is analogous.
Otherwise, $c$ and $c'$ differ on both $e$ and $f$, so
$b^e,b^f\notin\mathcal B$. In that case both functions are the identity
on $\mathcal X_b$.

If exactly one cochain belongs to $\mathcal B$, both functions fix
$\mathcal X_b$ pointwise. Finally, the case where none belongs to
$\mathcal B$ cannot occur, since $b\in\mathcal B$.
This finishes the proof.
\end{proof}

Finally, to show that~\eqref{eq:group-action} defines a group action,
we need to show that $z\mapsto Z_z$ is a homomorphism and that
$Z_z$ and $T_e$ commute for all $z\in\F^n$ and $e\in E(K_n)$.
For the former, we observe that
\[
 Z_{\boldsymbol0}=\id_{\mathcal X},
 \quad\text{and}\quad (Z_z\circ Z_{z'})(b,a)
 =\bigl(b+\delta(z+z'),a+(z+z')|_{S_b}\bigr)
 =Z_{z+z'}(b,a).
\]
For the latter, $T_e$ fixes $(b,a)$ if and only if it fixes
$Z_z(b,a)$. Indeed, $(b+\delta z)^e=b^e+\delta z$ lies in
$\mathcal B$ if and only if $b^e$ does.
If $T_e$ fixes $(b,a)$, both composites send it to $Z_z(b,a)$.
Otherwise,
\[
\begin{aligned}
 (Z_z\circ T_e)(b,a)
   &=\bigl(b^e+\delta z,\Phi_{b^e,b}(a)+z|_{S_{b^e}}\bigr),\\
 (T_e\circ Z_z)(b,a)
   &=\bigl(b^e+\delta z,
           \Phi_{b^e+\delta z,b+\delta z}(a+z|_{S_b})\bigr).
\end{aligned}
\]
Both second coordinates are potentials for $b^e+\delta z$ on
$S_{b^e}=S_{b^e+\delta z}$ and agree with $a+z|_{S_b}$ on
$S_b\cap S_{b^e}$, so they coincide by uniqueness in
\cref{lem:transport}.
Together with the relations for $T_e$ proved above, these identities
show that~\eqref{eq:group-action} defines a left action of
$\Gamma_n\times\F^n$ on $\mathcal X$.

\subsection{The fixed point}

Let
\[
   \xi_0\coloneqq(\boldsymbol{0},\boldsymbol{0})\in\mathcal X.
\]
Here the first zero denotes the zero $1$-cochain and the second the
zero potential on $S_{\boldsymbol 0}$.

\begin{lemma}\label{lem:fixed-point}
Under the group action~\eqref{eq:group-action},
the point $\xi_0$ is fixed by $L_{n,k}$ and moved by $(1,\mathbf1)$.
\end{lemma}

\begin{proof}
To prove that $L_{n,k}$ fixes $\xi_0$, it suffices to show that
each of its generators fixes $\xi_0$.
We first show this for $(\lambda,\boldsymbol0)$ with
$\lambda\in[H_I,H_I]$, where $I\subseteq[n]$ and $|I|\le k+1=r$.
Expanding $\lambda$ as a product of commutators gives a word in
the letters $x_{uv}$ with $\{u,v\}\cap I\ne\varnothing$,
each occurring an even number of times.

As this word acts on $\xi_0$, we claim that no transition is blocked
and that every intermediate state $(b,a)$ satisfies
\[
 b_{uv}=0\quad\text{for all distinct }u,v\in[n]\setminus I
 \qquad\text{and}\qquad a|_{S_b\setminus I}=\boldsymbol0.
\]
Both conditions hold initially. Suppose they hold at $(b,a)$,
and let $x_{uv}$ be the next letter. Since $b$ is zero on all
edges inside $[n]\setminus I$ and $uv$ meets $I$, the cochain
$b'=b^{uv}$ is also zero on these edges. Every odd triangle of
$b'$ therefore meets $I$, so there are at most $|I|\le r$
vertex-disjoint odd triangles. Hence $b'\in\mathcal B$, so the
transition is not blocked and the next state $(b',a')$ satisfies
the first condition. For the second condition, we have
$|(S_b\cap S_{b'})\setminus I|\ge n-7r>0$.
The potential $a'$ agrees with $a$ on this intersection, so it
vanishes at a vertex outside $I$. Since $b'$ is zero on all edges
inside $S_{b'}\setminus I$, the potential $a'$ is constant there,
and hence vanishes throughout this set. This preserves the second
condition.

At the end, the value of every edge has been flipped an even number of times,
so $b=\boldsymbol0$. Its potential $a$ is constant on
$S_{\boldsymbol0}$ and vanishes on the nonempty set
$S_{\boldsymbol0}\setminus I$, so $a=\boldsymbol0$.
Thus $(\lambda,\boldsymbol0)$ fixes $\xi_0$, and consequently
$\Lambda_{n,k}\times\{\boldsymbol0\}$ fixes $\xi_0$.

Next we show that $(s_i,e_i)$ fixes $\xi_0$.
Apply the same invariant argument to the star word $s_i$ with
$I=\{i\}$. The final cochain is $\delta e_i$, and the final
potential vanishes on $S_{\delta e_i}\setminus\{i\}$.
Since $S_{\delta e_i}=S_{\boldsymbol0}$ and
$e_i|_{S_{\boldsymbol0}}$ is the unique potential for $\delta e_i$
on this set that vanishes outside $\{i\}$, we obtain
\[
 (s_i,\boldsymbol0)\cdot\xi_0
 =\bigl(\delta e_i,e_i|_{S_{\boldsymbol0}}\bigr)
 =Z_{e_i}(\xi_0).
\]
Since $(s_i,e_i)=(1,e_i)(s_i,\boldsymbol0)$, we get
\[
 (s_i,e_i)\cdot\xi_0
 =Z_{e_i}\bigl((s_i,\boldsymbol0)\cdot\xi_0\bigr)
 =Z_{e_i}^2(\xi_0)
 =\xi_0.
\]
We have now shown that $L_{n,k}$ fixes $\xi_0$.

Finally, $\delta\mathbf1=\boldsymbol 0$, so
\[
   (1, \mathbf 1) \cdot \xi_0 = Z_{\mathbf 1} \xi_0 = (\boldsymbol{0},\mathbf1|_{S_{\boldsymbol 0}})\ne \xi_0.\qedhere
\]
\end{proof}

\begin{proof}[Proof of \cref{thm:separation}]
By \cref{lem:fixed-point},
$L_{n,k}$ fixes $\xi_0$, while $(1,\mathbf1)$ moves it.
\end{proof}

\begin{corollary}\label{thm:clique}
For every $k\geq0$, it holds that $\cV_k\noto K_{45k+50}$.
\end{corollary}

\begin{proof}
Put $n=9k+10$, so that $5n=45k+50$. An oddomorphism from a
graph in $\cV_k$ to $K_{5n}$ would, by
\cref{thm:boundary}, yield an oddomorphism to $K_n$ with
the same vortex width and all odd vertices on the boundary.
\cref{thm:group-obstruction} would give
$(1,\mathbf1)\in L_{n,k}$, contradicting
\cref{thm:separation}.
\end{proof}
 \section{Reducing to a Planar Graph with One Vortex}
\label{sec:structure}

This section concerns graphs drawn on surfaces with vortices, see \cref{def:drawing}, and their pairwise vertex-disjoint connected subgraphs.
We show that among sufficiently many such subgraphs, one is a planar graph with one vortex of the same width.
Although we were not able to find a precise reference,
we believe that \cref{thm:reduce_genus_vortex} and the techniques involved in its proof are standard \cite{diestel_excluded_2012, kawarabayashi_quickly_2021,lokshtanov_highly_2022}.
We also thank Carsten Thomassen for his suggestions which
improved the proof.

\begin{theorem} \label{thm:reduce_genus_vortex}
    Let $e, \ell, k \geq 0$ and put $f(e, \ell, k) \coloneqq (2e + \ell)(2k + 3) + 1$.
    Let $F \in \cV_{e,\ell,k}$.
    Every collection of $f(e, \ell, k)$ pairwise vertex-disjoint connected subgraphs of $F$ contains a member $F^* \in \cV_{0,1,k}$.
\end{theorem}

We apply \cref{thm:reduce_genus_vortex} as follows.
Here, $f \colon \mathbb{N}^3 \to \mathbb{N}$ is the function from \cref{thm:reduce_genus_vortex}.

\begin{corollary} \label{thm:main-reduction}
    Let $e, \ell, k,n \geq 0$ be such that $\cV_{0,1,k} \noto K_n$.
    Then $\cV_{e,\ell,k} \noto K_{f(e,\ell, k) n}$.
\end{corollary}

\begin{proof}
    Suppose that some graph  $F \in \cV_{e, \ell, k}$ admits an oddomorphism $F \oddto K_{f(e,\ell, k) n}$.
    Let $G_1, \dots, G_{f(e, \ell, k)}$ be pairwise vertex-disjoint subgraphs of $K_{f(e,\ell, k) n}$ that are isomorphic to $K_n$.
    By \cref{lem:oddo-minors}, 
    there exist pairwise vertex-disjoint connected subgraphs $F_1, \dots, F_{f(e, \ell, k)}$ of $F$ and oddomorphisms $F_i \oddto G_i \cong K_n$ for $1 \leq i \leq f(e, \ell, k)$.
    By \cref{thm:reduce_genus_vortex},
    one of the graphs $F_i$ is in $\cV_{0, 1, k}$ contradicting the assumption that $\cV_{0,1,k} \noto K_n$.
\end{proof}

The proof of \cref{thm:reduce_genus_vortex} proceeds by induction on $2e + \ell$. If a subgraph~$H_1$ of $F$
contains vertices of two societies, then a strip along a path in $H_1$ allows merging the two societies, hence vortices, into one.
If $H_1$ contains vertices of at most one society and is not otherwise planar,
then we cut the surface along a cycle of $H_1$ that may pass through the disc of the vortex.
This decreases the Euler genus, and the vortex may fall apart into two. To ensure that the width of the merged vortex does
not increase in the first case, and that no edges cross over the split between the vortices in the second case,
we must discard at most $2(k+1)$ additional subgraphs.

\begin{proof}[Proof of \cref{thm:reduce_genus_vortex}]
    Fix $k \geq 0$. The proof proceeds by induction on $\Phi \coloneqq 2e + \ell$.
    Let $F \in \cV_{e,\ell,k}$ have a drawing in a closed surface $\Sigma$ with $\eg(\Sigma) \leq e$, with
    $\ell$ vortices of width $\leq k$ with discs $\Delta_s$, societies $\Omega_s$, 
    edge sets $E_s$, and linear decompositions $(\beta_s, \tau_s)$ with $\beta_s = (B^s_1, \dots, B^s_{n_s})$ 
    for $s \in [\ell]$. Let $H_1, \dots, H_m$ be pairwise vertex-disjoint connected subgraphs of $F$, 
    where $m \geq (2k+3)\Phi + 1$. We will show that $H_i \in \cV_{0,1,k}$ for some $i \in [m]$.

    Let $H_{1,0}$ be the drawn part of $H_1$.
    Say $H_1$ \emph{touches} the disc $\Delta_s$ if $\Omega_s \cap V(H_1) \neq \emptyset$, and it is \emph{flat} if it touches no disc; then $H_1 = H_{1,0}$.
    If $H_1$ is not flat, then every connected component of $H_{1,0}$ contains a society vertex, as $H_1$ is connected.

    \begin{claim} \label{cl:find_z}
    To find the desired subgraph $H_i \in \cV_{0,1,k}$, it suffices to
    find a set $Z \subseteq V(F)$ with $|Z| \leq 2(k+1)$ and a drawing of $F' \coloneqq F - V(H_1) - Z$ in a closed surface $\Sigma'$ 
    of Euler genus $\eg(\Sigma') \leq e'$ 
    with $\ell'$ vortices of width $\leq k$ such that $\Phi' \coloneqq 2e' + \ell' \leq \Phi - 1$.
    \end{claim}
    \begin{claimproof}
    Throw away $H_1$ and the subgraphs $H_j$ that meet $Z$;
    since they are pairwise disjoint, there are at most $|Z|$ such $H_j$.
    The remaining subgraphs are subgraphs of $F'$, and there are at least $m - 1 - |Z| \geq (2k+3)\Phi + 1 - 1 - (2k+2) = (2k+3)(\Phi - 1) + 1 \geq (2k+3)\Phi' + 1
    = f(e',\ell',k)$ of them. By the induction hypothesis, one of them lies in $\cV_{0,1,k}$.
    \end{claimproof}
    We split into two cases to find $Z$ and $\Sigma'$.

    \begin{figure}
        \centering
        \resizebox{\textwidth}{!}{\begin{tikzpicture}[
    vertex/.style={circle,draw,fill=white,inner sep=1.2pt,minimum size=6.5mm,font=\small},
    bag/.style={draw,rounded corners=3pt,fill=gray!10,align=center,inner sep=3pt,font=\small},
    disc/.style={draw=blue!70!black,dashed,thick,fill=blue!8},
    red vertex/.style={circle,fill=red,inner sep=1.8pt},
    other vertex/.style={circle,fill=black,inner sep=1.5pt},
    f edge/.style={black,thick},
    h edge/.style={red,thick},
]

\def\rad{2}
\def\bx{9}

\path[disc] (0,0) circle (\rad);
\path[disc] (\bx,0) circle (\rad);
\node[blue!70!black] at (0.95,-1.0) {$\Delta_a$};
\node[blue!70!black] at ($(\bx,0)+(0.15,-1.15)$) {$\Delta_b$};

\node[vertex] (u1) at (110:\rad) {$u_1$};
\node[vertex] (u2) at (180:\rad) {$u_2$};
\node[vertex] (u3) at (255:\rad) {$u_3$};
\node[vertex] (x)  at (0:\rad)   {$x$};
\node[vertex] (u5) at (45:\rad)  {$u_5$};

\node[vertex] (v6) at ($(\bx,0)+(120:\rad)$)  {$v_6$};
\node[vertex] (v5) at ($(\bx,0)+(60:\rad)$)   {$v_5$};
\node[vertex] (v4) at ($(\bx,0)+(0:\rad)$)    {$v_4$};
\node[vertex] (v2) at ($(\bx,0)+(-50:\rad)$)  {$v_3$};
\node[vertex] (v3) at ($(\bx,0)+(-110:\rad)$) {$v_2$};
\node[vertex] (y)  at ($(\bx,0)+(180:\rad)$)  {$y$};

\draw[f edge] (u1) -- (u2) (u1) -- (u3) (u2) -- (x) (u5) -- (u3);
\draw[f edge] (v6) -- (v5) (v6) -- (v4) (v6) -- (v2) (v6) -- (v3)
      (y) -- (v5) (y) -- (v4) (y) -- (v3);

\node[red vertex] (r1) at (4.5,1.6) {};
\node[red vertex] (r2) at (6.6,3.2) {};
\node[red vertex] (r3) at (4.5,0) {};
\node[other vertex] (o) at (1.6,-2.4) {};
\node[other vertex] (oo) at (4.5,-1.8) {};

\draw[f edge] (u5) -- (r1) (u3) -- (o) -- (oo) -- (v3);
\draw[f edge] (r3) -- (oo);
\draw[h edge] (x) -- (r3) -- (y) (r1) -- (r3) (r1) -- (r2);
\draw[h edge] (r2) -- (v5);

\node[bag] at (-1.5,2.6)  {$u_1$\\$u_2$\\$u_3$};
\node[bag] at (-2.9,0)    {$u_2$\\$x$\\$u_3$};
\node[bag] at (-1.3,-2.6) {$u_3$\\$x$\\$u_5$};
\node[bag] at (2.6,-0.8) {$x$\\$u_5$};
\node[bag] at (1.55,2.2)  {$u_5$};

\node[bag] at (7.3,2.2)   {$v_6$};
\node[bag] at (10.8,2.4)   {$v_5$\\$v_6$\\$y$};
\node[bag] at (11.8,0)    {$v_4$\\$v_6$\\$y$};
\node[bag] at (11,-2.2) {$v_3$\\$v_6$\\$y$};
\node[bag] at (8.9,-2.9)  {$v_2$\\$v_6$\\$y$};
\node[bag] at (6.4,-0.8) {$y$\\$v_2$};

\node at (5.7, 1.8) {\textcolor{red}{$H_{1,0}$}};

\node[rotate=-90,scale=2] at (4.5,-4.1) {$\rightsquigarrow$};

\begin{scope}[yshift=-8cm]
\def\h{0.5}
  \pgfmathsetmacro{\ang}{asin(\h/\rad)}
  \path[disc]
    (\ang:\rad)
      arc[start angle=\ang, end angle=360-\ang, radius=\rad]
      -- ($(\bx,0)+(180+\ang:\rad)$)
      arc[start angle=180+\ang, end angle=540-\ang, radius=\rad]
      -- cycle;
  \node[blue!70!black] at (4.5,0) {$\Delta'$};

  \node[vertex] (u1') at (110:\rad) {$u_1$};
  \node[vertex] (u2') at (180:\rad) {$u_2$};
  \node[vertex] (u3') at (255:\rad) {$u_3$};

  \node[vertex] (v6') at ($(\bx,0)+(120:\rad)$) {$v_6$};
  \node[vertex] (v4') at ($(\bx,0)+(0:\rad)$)   {$v_4$};
  \node[vertex] (v2') at ($(\bx,0)+(-50:\rad)$) {$v_3$};

  \draw[f edge] (u1') -- (u2') (u1') -- (u3');
  \draw[f edge] (v6') -- (v4') (v6') -- (v2');

  \node[other vertex] (o') at (1.6,-2.4) {};
  \node[other vertex] (oo') at (4.5,-1.8) {};
  \draw[f edge] (u3') -- (o');
  \draw[f edge] (oo') -- (o');

\node[bag] at (-1.5,2.6) {$u_1$\\$u_2$\\$u_3$};
  \node[bag] at (-2.9,0) {$u_2$\\$u_3$};
  \node[bag] at (-1.3,-2.2) {$u_3$};
  \node[bag,minimum width=5mm,minimum height=4mm] at (1.55,2.2) {};

  \node[bag] at (7.3,2.2)   {$v_6$};
  \node[bag] at (10.8,1.9)   {$v_6$};
  \node[bag] at (11.8,0)    {$v_4$\\$v_6$};
  \node[bag] at (11,-2.15) {$v_3$\\$v_6$};
  \node[bag] at (8.6,-2.6)  {$v_6$};
\end{scope}
\end{tikzpicture}
 }
        \caption{An example of Case 1 with $k = 2$ and societies
        $\Omega_a = \{u_1,u_2,u_3,u_4 = x,u_5\}$ and $\Omega_b = \{v_1 = y, v_2, v_3, v_4, v_5, v_6\}$.
        Red edges and vertices belong to $H_{1,0}$.
        Bags of the linear decompositions of $\Omega_a$ and $\Omega_b$ (top) and $\Omega'$ (bottom) are
        drawn around the outside of the respective vortex disks.
        The order of the bags of the latter decomposition begins at the empty bag and proceeds counterclockwise.
        The problematic vertex $u_5 \in Z$ is removed.}
        \label{fig:merge-vortices}
    \end{figure}
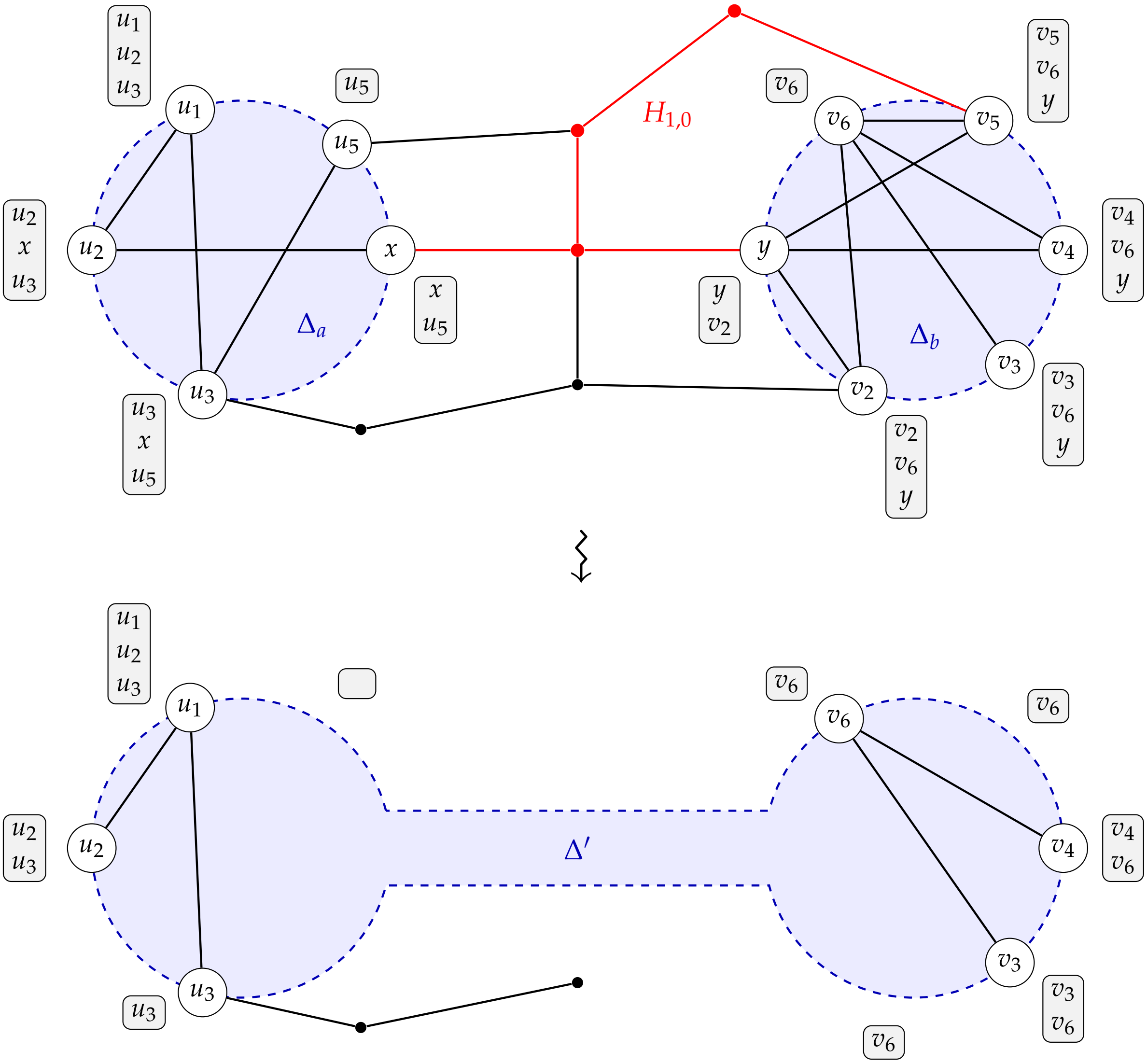

    \emph{Case 1: $H_1$ touches two discs.}
    See \cref{fig:merge-vortices}.
    Since $H_1$ is connected, it contains a path $P$ in $H_{1,0}$ that intersects two distinct societies
    $\Omega_a$ and $\Omega_b$ exactly at its endpoints $x \in \Omega_a$ and $y \in \Omega_b$, 
    and intersects no other societies.
    Let $S$ be a thin regular neighbourhood of $P$ in $\Sigma \setminus \bigcup_s \inter(\Delta_s)$.
    It is a closed disc that meets $\Delta_a$ and $\Delta_b$ in short arcs around $x$ and $y$ and avoids the 
    other discs and the drawn part of $F - V(H_1)$.
    Thus $\Delta' \coloneqq \Delta_a \cup S \cup \Delta_b$ is a closed disc.

    We would like $\Delta'$ to be
    the disk of a new merged vortex for $F - V(H_1)$, but cannot necessarily combine the linear decompositions of
    $\Omega_a$ and $\Omega_b$ without deleting more vertices, hence the need for the set $Z$ in \cref{cl:find_z}.
    Let $Z = B^a_{\tau_a(x)} \cup B^b_{\tau_b(y)}$. Since all vortices have width at most $k$,
    we have $|Z| \leq 2(k+1)$, as desired. 
    Let $F' = F - V(H_1) - Z$ be the subgraph from \cref{cl:find_z}.
    The pair 
    \[
        (\beta'_a, \tau'_a) := ((B^a_1, \ldots, B^a_{\tau_a(x)-1}, B^a_{\tau_a(x)+1}, \ldots, B^a_{n_a}) \cap V(F'), \tau_a|_{\Omega_a \cap V(F')})
    \]
    is (after appropriate reindexing) 
    a width $\leq k$ linear decomposition of $(\Omega_a \cap V(F'), E_a \cap E(F'))$
    (the bag $B^a_{\tau_a(x)} \cap V(F')$ is empty by definition of $F'$, so we can remove it; 
    also recall that the maps $\tau$ do not have to be surjective) and similarly for $b$.
    We claim that $(\beta',\tau')$ is a width $\leq k$ linear decomposition of
    $(\Omega', E') := ((\Omega_a \cup \Omega_b) \cap V(F'), (E_a \cup E_b) \cap E(F'))$, where
    \begin{equation} \label{eq:beta_prime}
        \beta' = (B^a_{\tau_a(x)+1}, B^a_{\tau_a(x)+2}, \ldots, B^a_{\tau_a(x)-1}, 
        B^b_{\tau_b(y)\pm 1}, B^b_{\tau_b(y) \pm 2}, \ldots, B^b_{\tau_b(y) \mp 1}) \cap V(F')
    \end{equation}
    (with indices taken mod $n_a$ and mod $n_b$, respectively)
    and $\tau'$ is induced by $\tau_a|_{\Omega_a \cap V(F')}$ and $\tau_b|_{\Omega_b \cap V(F')}$ to define a cyclic order of $\Omega'$ around $\bd(\Delta')$
    for appropriate choice of $+$ or $-$ in \eqref{eq:beta_prime} (depending on the clockwise/counterclockwise order
    of $\Omega_a$ and $\Omega_b$). Indeed, it only
    remains to show that the set $I_u$ of bags in $(\beta',\tau')$ containing each $u \in \Omega'$ forms an interval.
    Every interval from $\beta_a'$ is preserved as an interval in $\beta'$, except possibly some $I_u$ containing 
    $\tau_a(x)+1$ and $\tau_a(x)-1$. However, any such $u$, if problematic, would have been contained in
    $B^a_{\tau_a(x)} \subseteq Z$, and hence is not in $V(F')$. Similar reasoning applies for $b$
    and $\Omega_a \cap \Omega_b = \varnothing$, so $(\beta',\tau')$ is a linear decomposition of width $\leq k$ of $\Omega'$.

    Thus $(\Omega',E')$ is a vortex of width $\leq k$ around $\Delta'$.
    Together with the other discs, we obtain a drawing of $F'$ in $\Sigma' \coloneqq \Sigma$ with $\ell' = \ell - 1$ vortices of 
    width $\leq k$. Therefore $\Phi' = \Phi - 1$, satisfying the requirements of \cref{cl:find_z}, and we are done.

    \emph{Case 2: $H_1$ touches at most one disc.}
    Call this disc $\Delta_s$ if it exists. Let $U$ be the union of $\Delta_s$, if it exists, with 
    a thin regular neighbourhood of the drawn part $H_{1,0}$ in $\Sigma \setminus \bigcup_t \inter(\Delta_t)$ that avoids 
    the drawn part of $F - V(H_1)$ and the discs other than $\Delta_s$. This $U$
    is a compact surface, and it is connected, as $H_1$ is connected and, if $H_1$ is not flat, then
    every component of $H_{1,0}$ contains a vertex of $\Omega_s$ and hence connects with $\Delta_s$.

    Suppose $U$ is planar. Then pasting a disc onto every boundary circle of $U$ yields a sphere that contains $H_{1,0}$.
    If $H_1$ is flat, then $H_1 = H_{1,0}$ is planar, so $H_1 \in \cV_{0,0,k} \subseteq \cV_{0,1,k}$.
    Otherwise, every edge of $H_1$ is drawn or is in $E_s$, and
    the restriction of $(\beta_s, \tau_s)$ to $\Omega_s \cap V(H_1)$ is a linear decomposition of width $\leq k$ of the vortex 
    $(\Omega_s \cap V(H_1), E_s \cap E(H_1))$. Thus
    $H_1$ has a drawing in the sphere with one vortex of width $\leq k$ -- that is, $H_1 \in \cV_{0,1,k}$.

    Now assume $U$ is not planar.
    The goal is to decrease the genus of $\Sigma$ by one, possibly in exchange for an additional vortex.
    If $H_1$ is flat, let $T$ be a spanning tree of $H_{1,0} = H_1$.
    Otherwise, let $T$ be a spanning forest of $H_{1,0}$ in which every tree contains exactly one vertex of $\Omega_s$.
    Let $S_0 \subseteq U$ be a thin regular neighbourhood of $T$, unioned with $\Delta_s$ if $H_1$ is not flat.
    The neighbourhood of each component of $T$ (a tree) forms a closed disc
    meeting $\Delta_s$ in a single arc if $H_1$ is not flat, so $S_0$ is a closed disc.
    Let $e_1, \dots, e_r$ be the edges of $H_{1,0}$ that are not in $T$. There are thin neighbourhoods $N_{e_i}$ of each
    $e_i$ such that $U = S_0 \cup N_{e_1} \cup \dots \cup N_{e_r}$ reconstructs~$U$.
    Let $S_i \coloneqq S_0 \cup N_{e_1} \cup \dots \cup N_{e_i}$ for $i \in [r]$.
    Since $S_0$ is planar but $U = S_r$ is not, there is a least $j \in [r]$ such that $S_j$ is not planar.
    Write $e_j = uv$ and define the following simple closed curve $C$ in the interior of $U$ (see \cref{fig:mobius_band}).
    If $u$ and $v$ lie in the same tree of $T$, then $C$ is the cycle formed by $e_j$ and the path from $u$ to $v$ in 
    $T$. Otherwise, let $x, y \in \Omega_s$ be the society vertices of the trees of $u$ and $v$.
    Then $C$ is formed by $e_j$, 
    the paths from $u$ to $x$ and from $v$ to $y$ in $T$, and a \emph{chord} of $\Delta_s$ from $x$ to $y$,
    i.e.\ an arc in $\Delta_s$ that meets $\bd(\Delta_s)$ only in $x$ and $y$.

    \begin{figure}
        \centering
        \resizebox{.8\textwidth}{!}{\begin{tikzpicture}[
    dot/.style={circle,fill,inner sep=2.1pt},
    usurf/.style={blue!15},
    uedge/.style={blue!70!black},
]

\coordinate (x) at (4.36,3.96);
\coordinate (y) at (9.48,1.51);
\coordinate (a) at (2.0,4.35);
\coordinate (b) at (3.9,5.2);
\coordinate (u) at (6.64,5.1);
\coordinate (v) at (10.64,1.1);
\coordinate (l1) at (9.9,0.45);
\coordinate (l2) at (11.3,0.3);

\begin{scope}[line cap=round,line join=round]
  \filldraw[uedge,line width=1.6pt] (7.6,2.8) ellipse (6.3cm and 1.35cm);
  \draw[uedge,line width=15.8pt] (x) -- (a) -- (b) -- (u) -- (x);
  \draw[uedge,line width=15.8pt] (y) -- (v) -- (l1) (v) -- (l2);
\end{scope}

\fill[usurf] (7.6,2.8) ellipse (6.3cm and 1.35cm);

\fill[usurf] plot[smooth] coordinates {(6.59,5.35) (8.58,5.85) (10.33,5.93) (11.5,4.94) (12.09,3.81) (12.25,3.0) (12.355,2.41) (12.56,1.84) (12.52,1.5) (12.3,1.37) (11.5,1.35) (10.64,1.35) (10.64,0.85) (11.5,0.85) (12.5,0.85) (12.9,0.95) (13.06,1.3) (13.04,1.96) (12.645,2.49) (12.25,3.0) (11.81,3.69) (11.1,4.66) (10.27,5.43) (8.62,5.35) (6.69,4.85)} -- cycle;
\draw[uedge,line width=0.8pt] plot[smooth] coordinates {(6.59,5.35) (8.58,5.85) (10.33,5.93) (11.5,4.94) (12.09,3.81) (12.25,3.0) (12.355,2.41) (12.56,1.84) (12.52,1.5) (12.3,1.37) (11.5,1.35) (10.64,1.35)};
\draw[uedge,line width=0.8pt] plot[smooth] coordinates {(10.64,0.85) (11.5,0.85) (12.5,0.85) (12.9,0.95) (13.06,1.3) (13.04,1.96) (12.645,2.49) (12.25,3.0) (11.81,3.69) (11.1,4.66) (10.27,5.43) (8.62,5.35) (6.69,4.85)};

\begin{scope}[line cap=round,line join=round]
  \draw[usurf,line width=14.2pt] (x) -- (a) -- (b) -- (u) -- (x);
  \draw[usurf,line width=14.2pt] (y) -- (v) -- (l1) (v) -- (l2);
\end{scope}

\draw[uedge,dash pattern=on 2pt off 2pt] (6.98,5.45) -- (7.08,4.94);
\draw[uedge,dash pattern=on 2pt off 2pt] (11.15,1.35) -- (11.15,0.85);
\draw[uedge,dash pattern=on 2pt off 2pt] (4.36,5.43) -- (4.34,4.93);
\draw[uedge,dash pattern=on 2pt off 2pt] ($(u) + (0,0.28)$) -- (5.6,4.88);

\draw[line width=1.3pt] (b) -- (x) -- (a) -- (b) -- (u) -- (x);
\draw[line width=1.3pt] plot[smooth] coordinates {(6.64,5.1) (8.6,5.6) (10.3,5.68) (11.3,4.8) (11.95,3.75) (12.25,3.0) (12.5,2.45) (12.8,1.9) (12.82,1.4) (12.6,1.15) (12.0,1.1) (11.3,1.1) (10.64,1.1)};
\draw[line width=1.3pt] (y) -- (v) -- (l1) (v) -- (l2);

\draw[red,line width=2.2pt,dash pattern=on 3pt off 5pt]
    (x) -- (u) plot[smooth] coordinates {(6.64,5.1) (8.6,5.6) (10.3,5.68) (11.3,4.8) (11.95,3.75) (12.25,3.0) (12.5,2.45) (12.8,1.9) (12.82,1.4) (12.6,1.15) (12.0,1.1) (11.3,1.1) (10.64,1.1)} -- (y) -- (x);
\begin{scope}
  \clip (12.25,3.0) circle (0.2);
  \fill[usurf] (12.25,3.0) circle (0.2);
  \draw[uedge,line width=0.8pt] plot[smooth] coordinates {(12.09,3.81) (12.25,3.0) (12.355,2.41)};
  \draw[uedge,line width=0.8pt] plot[smooth] coordinates {(11.81,3.69) (12.25,3.0) (12.645,2.49)};
  \draw[line width=1.3pt] plot[smooth] coordinates {(11.95,3.75) (12.25,3.0) (12.5,2.45)};
\end{scope}

\draw[green!50!black,line width=1.5pt,line join=round]
  (5.2,3.7) -- (5.1,4.05) -- (6.69,4.85)
  -- plot[smooth] coordinates {(6.69,4.85) (8.62,5.35) (10.27,5.43) (11.1,4.66) (11.81,3.69) (12.25,3.0) (12.645,2.49) (13.04,1.96) (13.06,1.3) (12.9,0.95) (12.5,0.85) (11.5,0.85)}
  -- (11.19,0.85) -- (11.504,0.468) arc[start angle=39.5, end angle=-140.5, radius=0.264]
  -- (10.609,0.722) -- (10.074,0.252) arc[start angle=-48.7, end angle=-228.7, radius=0.264]
  -- (10.128,1.001) -- (9.392,1.261) arc[start angle=250.5, end angle=185, radius=0.264]
  .. controls (8.2,1.5) and (5.4,2.4) .. (5.3, 3.4);
\node[green!50!black] at (6.3,2) {$D$};

\foreach \p in {x,y,a,b,u,v,l1,l2} \node[dot] at (\p) {};
\node[below=3pt] at (x) {$x$};
\node[above=3pt] at (y) {$y$};
\node[uedge] at (2.6,2.8) {$\Delta_s$};
\node at ($(u)+(0.2,-0.4)$) {$u$};
\node at ($(v)+(-0.05,-0.25)$) {$v$};
\node[red] at (7.2,3.1) {$C$};

\node[uedge] (lab) at (13.2,6) {$N_{e_j} = N_{e_2}$};
\draw[uedge] (lab) to[bend right=20] (10.7,5.6);

\node[uedge] (lab2) at ($(b)!0.5!(u) + (0,0.9)$) {$N_{e_1}$};
\draw[uedge] (lab2) -- ($(lab2) - (0,0.73)$);

\node[uedge] (laba) at ($(u) + (0.9,0.9)$) {$\alpha$};
\draw[uedge] (laba) -- ($(u) + (0.38,0.27)$);

\node[uedge] (labaa) at ($(v) + (1.3,-0.6)$) {$\alpha'$};
\draw[uedge] (labaa) -- ($(v) + (0.5,-0.12)$);
\end{tikzpicture}
 }
        \caption{Case 2 for a non-flat $H_1$ and $N_{e_j} = N_{e_2}$ is attached in two places to the same boundary
        circle of $S_{j-1} = S_1$ as a M\"obius band.
        The blue shaded nonplanar surface is $S_j = S_2$, the red dashed curve is $C$, and the green curve is $D$.
        For visual clarity, $D$ follows a path slightly different from -- 
        but homeomorphic to in $S_j \setminus C$ -- the one described in the proof of \cref{cl:separate}.}
        \label{fig:mobius_band}
    \end{figure}
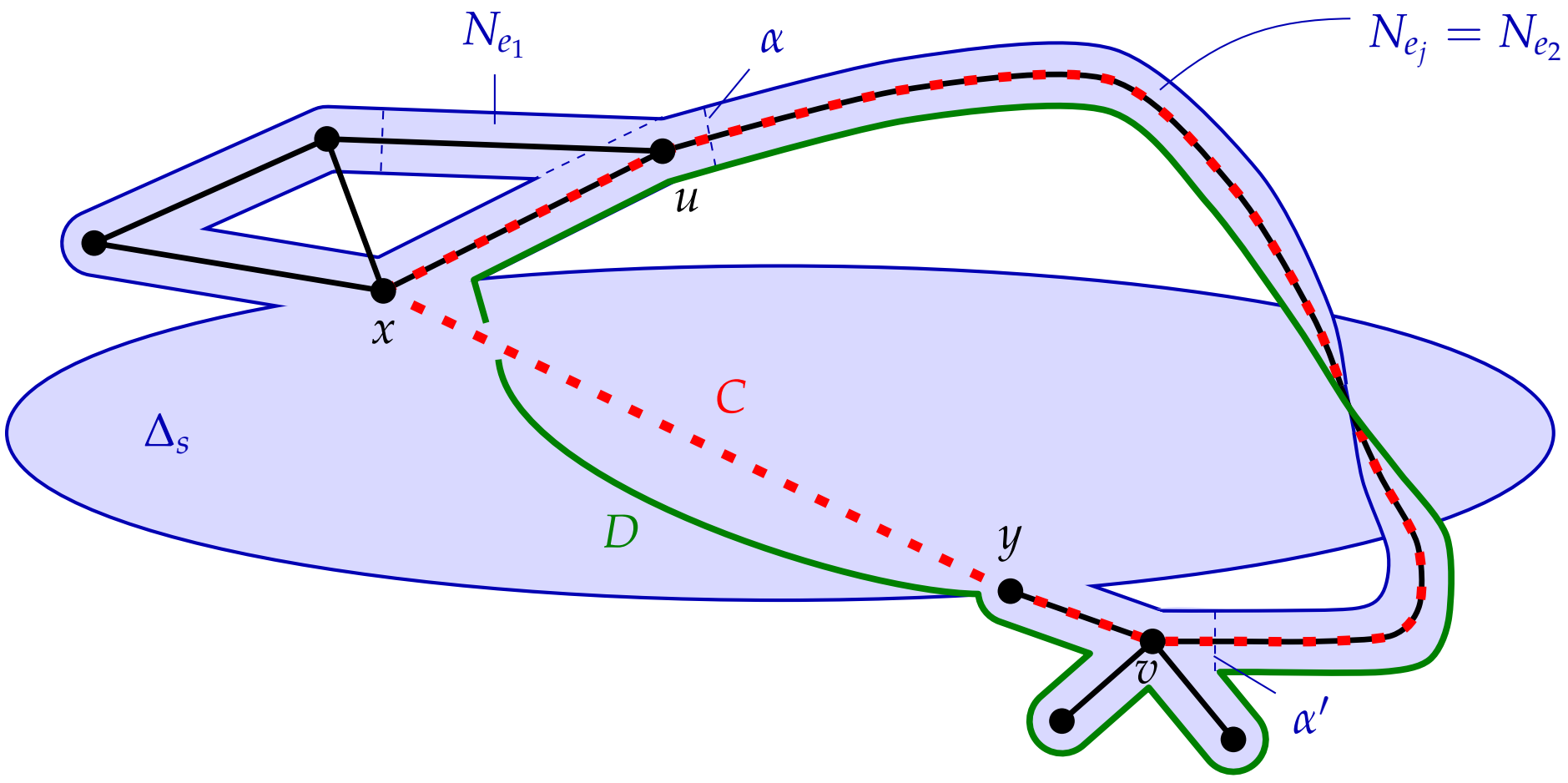

    \begin{claim} \label{cl:separate}
        The closed curve $C$ does not separate $S_j$ (that is, $S_j \setminus C$ is connected).
    \end{claim}
    \begin{claimproof}
        The surface $S_j$ is constructed from the planar surface $S_{j-1}$ by attaching the closed disk
        $N_{e_j}$ along two disjoint arcs $\alpha, \alpha'$ of $\bd(S_{j-1}) \cap \bd(N_{e_j})$. 
        The curve $C$ intersects $\bd(S_{j-1})$ exactly at the two intersection points between $e_j$ and
        $\bd(S_{j-1})$; one such point is in $\alpha$ and the other is in $\alpha'$. 
        If $\alpha$ and $\alpha'$ are contained in the
        same boundary circle of $S_{j-1}$, then attaching $N_{e_j}$ without a twist splits this circle into two and 
        yields a planar surface again, contradicting non-planarity of $S_j$. Hence either $\alpha$ and $\alpha'$ 
        are contained in distinct boundary circles of $S_{j-1}$, or they are contained in the same boundary circle and
        $N_{e_j}$ is attached with a twist -- as a M\"obius band. In both cases, we use the fact that, if some other closed
        curve $D$ in $S_j$ intersects $C$ exactly once, then $C$ does not separate $S_j$
        (indeed, removing a short arc of $D$ around the intersection yields a connected set that avoids $C$ and joins the points near 
        $C$ on both sides of $C$, and every component of the complement of $C$ comes close to $C$).

        In the first case, $D$ starts at one endpoint of $\alpha$, proceeds along one boundary segment of $N_{e_j}$ between
        $\alpha$ and $\alpha'$ until it reaches an endpoint of $\alpha'$ on another boundary circle of $S_{j-1}$, then follows
        the non-$\alpha'$ segment of this boundary circle around to the other endpoint of $\alpha'$. Having now
        moved to the `other side' of $C$ without intersecting $C$ (as $C$ only intersects $\bd(S_{j-1})$ inside $\alpha$ and
        $\alpha'$), $D$ now follows $\alpha'$ until it approaches $C$, then proceeds close to $C$ in the interior of $S_{j-1}$
        until reaching $\alpha$ again. Finally, $D$ follows $\alpha$ back to its starting point, intersecting $C$
        a single time.

        In the second case, where $\alpha$ and $\alpha'$ are contained in the same boundary circle (shown in \cref{fig:mobius_band}), 
        $D$ follows a similar path,
        but, instead of following the second boundary circle to the `other side' of $C$, the twist in the band $N_{e_j}$ means
        $D$ is already on the `other side' of $C$ once it reaches $\alpha'$, without intersecting $C$.
    \end{claimproof}

    The bands $N_{e_{j'}}$ for $j' > j$ are attached along arcs of $\bd(S_0)$ that avoid $C$, so $C$ does not separate $U$ either.
    Since the ambient surface $\Sigma$ is connected, every component of the closure of $\Sigma \setminus U$ meets $\bd(U)$, 
    which avoids $C$. Hence, $C$ does not separate $\Sigma$.
    Let $N$ be a thin regular neighbourhood of $C$ in $\Sigma$, an annulus or a Möbius band.
    It avoids the drawn part of $F - V(H_1)$ and the discs other than $\Delta_s$, and it meets $\Delta_s$ only in a 
    thin neighbourhood of $C \cap \Delta_s$ (which could be empty). Let $\Sigma_C \coloneqq \Sigma \setminus \inter(N)$.
    Since $N \setminus C$ deformation retracts onto $\bd(N)$ and $C$ does not separate $\Sigma$ by \cref{cl:separate}, the surface $\Sigma_C$ is connected.
    Annuli, Möbius bands, and circles have Euler characteristic zero, so, by \eqref{eq:characteristic},
    \begin{equation} \label{eq:chi_sigma_c}
        \chi(\Sigma_C) = \chi(\Sigma) - \chi(N) + \chi(\bd(N)) = \chi(\Sigma).
    \end{equation}
    Since $\Sigma$ is closed (that is, it has $\kappa(\Sigma) = 0$ boundary circles),
    the boundary circles of $\Sigma_C$ are exactly the $\kappa(\Sigma_C) \geq 1$ boundary circles of $N$.
    Hence, applying \eqref{eq:eg-boundary} and \eqref{eq:chi_sigma_c},
    \[
        \eg(\Sigma_C) = 2 - \chi(\Sigma_C) - \kappa(\Sigma_C)
        \leq (2 - \chi(\Sigma) - \kappa(\Sigma)) - 1
        = \eg(\Sigma) - 1 
        \leq e - 1.
    \]
    Let $\Sigma'$ be the closed surface obtained by pasting a disc onto every boundary circle of $\Sigma_C$.
    Then $\eg(\Sigma') = \eg(\Sigma_C) \leq e - 1$, and the drawn part of $F - V(H_1)$ lies in $\Sigma_C \subseteq \Sigma'$.

    If $C$ contains no chord in $\Delta_s$, then let $Z \coloneqq \emptyset$.
    We replace $\Delta_s$, if $H_1$ is not flat, by the closed disc $\Delta_s \setminus \inter(N)$, which differs from $\Delta_s$ at most by a small half-disc around a vertex of $H_1$.
    This yields a drawing of $F' = F - V(H_1)$ in $\Sigma'$ with $\ell' = \ell$ vortices of width $\leq k$, so
    $\Phi' \leq 2(e-1) + \ell < \Phi - 1$ and we are done by \cref{cl:find_z}.

    If $C$ contains a chord from $x$ to $y$, then
    $\Delta_s \setminus \inter(N)$ consists of two closed discs $\Delta'$ and $\Delta''$. We split the vortex on $\Delta_s$ in two accordingly.
    Let $Z = B^s_{\tau_s(x)} \cup B^s_{\tau_s(y)}$, so $|Z| \leq 2(k+1)$, and
    let $F' := F - V(H_1) - Z$, as in \cref{cl:find_z}. Let 
    $\Omega',\Omega'' \subseteq \Omega_s \cap V(F')$ be the
    two cyclic subsequences of $\Omega_s \cap V(F')$ between $x$ and $y$,
    and similarly split the bags of the induced linear decomposition of
    $(\Omega_s \cap V(F'),E_s \cap E(F'))$ into $(\beta',\tau')$ and $(\beta'',\tau'')$,
    where $\beta'$ and $\beta''$ contain the bags indexed by the
    two cyclic subsequences of $[n_s]$ between $\tau_s(x)$ and $\tau_s(y)$, respectively.
    Note that every bag in $\beta'$ or $\beta''$ indeed contains only vertices of $\Omega'$
    or $\Omega''$, respectively, as any vertex contained in both a bag in $\beta'$ and a bag in $\beta''$
    would have been in $Z$, hence not in $F'$. This also implies that all $I_u$ are still intervals in
    $\beta'$ and $\beta''$. Furthermore, this implies that there is no
    edge between a vertex in $\Omega'$ and a vertex in $\Omega''$, as some bag in $\beta'$ or $\beta''$ would
    have contained both endpoints of such an edge.
    Thus replacing $\Delta_s$ by $\Delta'$ and $\Delta''$ yields 
    a drawing of $F'$ in $\Sigma'$ with $\ell' = \ell + 1$ vortices of width $\leq k$.
    Then $\Phi' \leq 2(e - 1) + (\ell + 1) = \Phi - 1$ and we are again 
    done by \cref{cl:find_z}.
\end{proof}
 \section{Simulating Edge Contractions by Bundling}
\label{app:minors}

The class $\cV_{e,\ell,k}$ of graphs that can be drawn on a surface of genus $\leq e$ with $\leq \ell$ vortices of width $\leq k$ is not minor-closed: It is closed under deleting edges and vertices but contracting edges that are part of the vortices may increase the vortex width.
In order to apply \cref{lem:clique-sums} in the next section, we need to pass to the minor-closure 
$\mV_{e,\ell,k}$ of $\cV_{e,\ell,k}$.
We do so by the following construction, which simulates contracting edges.

\begin{definition} \label{def:bundling}
    Let $F$ be a graph, $ab \in E(F)$, and $q \geq 0$.
    \emph{Replacing $ab$ by a bundle of size $q$} means deleting the edge $ab$ and adding $q$ new vertices, each of which is adjacent to $a$ and $b$ and to no other vertex.
    A graph is obtained from $F$ \emph{by bundling} if it is obtained from $F$ by replacing some of its edges by bundles.
\end{definition}

Note that all edges that are to be replaced by bundles are handled at once. We do not apply bundling iteratively.

\begin{lemma} \label{lem:uncontraction}
    Let $G$ be a graph.
    Let $F$ be a minor of a graph $\hF$ and let $\phi \colon F \oddto G$ be an oddomorphism.
    Then some graph obtained from a subgraph of $\hF$ by bundling admits an oddomorphism to $G$.
\end{lemma}
\begin{proof}
    Let $F'$ be a minimal subgraph of $\hF$ such that $F$ can be obtained from $F'$ by contracting edges.
    By minimality, the graph $F'$ has the property that the incident vertices of no edge $e \in E(F')$ that is contracted in $F$ share a neighbour.

    We show by induction on the number of edges that are contracted in $F'$ to obtain $F$ that some graph obtained from $F'$ by bundling admits an oddomorphism to $G$. 
    In the base case, $F = F'$ and $F$ admits an oddomorphism to $G$ by assumption.
    The inductive step is the following claim.

    \begin{claim} \label{clm:uncontract-edge}
        Let $H$ be a graph and $ab \in E(H)$ such that no vertex of $H$ is adjacent to both~$a$ and~$b$.
        If some graph obtained from $H/ab$ by bundling admits an oddomorphism to $G$,
        then some graph obtained from $H$ by bundling admits an oddomorphism to $G$.
    \end{claim}
    \begin{claimproof}
        Let $x$ be the vertex of $H/ab$ into which $ab$ is contracted.
        By assumption, every $y \in N_{H/ab}(x)$ is adjacent in $H$ to exactly one \emph{end} $s(y) \in \{a, b\}$.
Let $H^*$ be obtained from $H/ab$ by replacing the edges in a set $R \subseteq E(H/ab)$ by bundles,
        and let $\psi \colon H^* \oddto G$ be an oddomorphism.
        Let $g \coloneqq \psi(x)$.
        Every $u \in N_{H^*}(x)$ either is a vertex $y \in N_{H/ab}(x)$ with $xy \notin R$ or an inner vertex of the bundle replacing an edge $xy \in R$; in both cases, let $s(u) \coloneqq s(y)$.
        Let $A \coloneqq \{u \in N_{H^*}(x) \mid s(u) = a\}$ and $B \coloneqq \{u \in N_{H^*}(x) \mid s(u) = b\}$.
        Then $N_{H^*}(x) = A \uplus B$.
        Let
        \[
            W \coloneqq \left\{ w \in N_G(g) \ \middle|\ \lvert A \cap \psi^{-1}(w) \rvert \text{ is odd} \right\}.
        \]
        Let $H'$ be the graph obtained from $H^* - x$ by adding the vertices $a$ and $b$ and a vertex $z_w$ for every $w \in W$ such that
        $N_{H'}(a) = A \cup \{z_w \mid w \in W\}$, $N_{H'}(b) = B \cup \{z_w \mid w \in W\}$, and $N_{H'}(z_w) = \{a, b\}$.
        The graph $H'$ is obtained from $H$ by replacing $ab$ by a bundle of size $\lvert W \rvert$
        and every edge of $H$ corresponding to an edge in $R$ by a bundle of the same size as in $H^*$.
        No edge is replaced twice.

        Let $\psi'' \colon V(H') \to V(G)$ coincide with $\psi$ on $V(H^*) \setminus \{x\}$,
        and let $\psi''(a) \coloneqq \psi''(b) \coloneqq g$ and $\psi''(z_w) \coloneqq w$ for $w \in W$.
        We show that $\psi''$ is an oddomorphism.
        It is a homomorphism since $\psi(y) \in N_G(g)$ for all $y \in A \cup B = N_{H^*}(x)$ and $w \in N_G(g)$ for all $w \in W$.
        Let $p \in \mathbb{F}_2$ be the $\psi$-parity of $x$, and let $v \in N_G(g)$.
        Then
        \[
            \lvert A \cap \psi^{-1}(v) \rvert + \lvert B \cap \psi^{-1}(v) \rvert = \lvert N_{H^*}(x) \cap \psi^{-1}(v) \rvert \equiv p \mod 2.
        \]
        The vertex $a$ has $\lvert A \cap \psi^{-1}(v) \rvert$ neighbours in $\psi''^{-1}(v)$ if $v \notin W$, and one more if $v \in W$.
        By the definition of $W$, this number is even in both cases.
        Hence, $a$ is $\psi''$-even.
        The number of neighbours of $b$ in $\psi''^{-1}(v)$ is congruent to $\lvert B \cap \psi^{-1}(v) \rvert + \lvert A \cap \psi^{-1}(v) \rvert \equiv p$.
        Hence, $b$ has the parity $p$.
        For $w \in W$, the vertex $z_w$ has two neighbours in the fibre of $g$ and none in the other fibres.
        Hence, it is $\psi''$-even.
        Every vertex $y \in N_{H^*}(x)$ is adjacent to exactly one of $a$ and $b$, which replaces $x$ in the fibre of $g$, and to no vertex $z_w$.
        Hence, all vertices of $H^* - x$ keep their parity.
        The fibre of $g$ loses $x$ and gains the even vertex $a$ and the vertex $b$ of the parity of $x$.
        The fibre of $w \in W$ gains the even vertex $z_w$.
        Hence, every fibre of $\psi''$ contains an odd number of odd vertices.
    \end{claimproof}
    This completes the induction.
\end{proof}

\begin{corollary} \label{cor:minors}
    Let $e, \ell, k \geq 0$ and let $G$ be a graph.
    If $\cV_{e,\ell,k+1} \noto G$, then $\mV_{e,\ell,k} \noto G$.
\end{corollary}
\begin{proof}
    Let $F$ be a minor of a graph $\hF \in \cV_{e,\ell,k}$ that admits an oddomorphism to $G$.
    By \cref{lem:uncontraction}, some graph obtained from a subgraph of $\hF$ by bundling admits an oddomorphism to $G$.
    Since $\cV_{e,\ell,k}$ is closed under taking subgraphs, it suffices to show that replacing edges of a graph in $\cV_{e,\ell,k}$ by bundles yields a graph in $\cV_{e,\ell,k+1}$.
    Fix a drawing with vortices.
    Bundles replacing edges of the drawn part are drawn in a thin neighbourhood of the edge.
    Let $ab \in E_s$ be a vortex edge, let $((B_1, \dots, B_n), \tau_s)$ be the linear decomposition of $X_s$, and let $a, b \in B_t$.
    For every inner vertex $c$ of the bundle replacing $ab$, insert the bag $B_t \cup \{c\}$ immediately after $B_t$, add $c$ to $\Omega_s$ and $ac, bc$ to $E_s$,
    and place $c$ on $\bd(\Delta_s)$ as an isolated vertex of the drawn part, according to the new cyclic order.
    Since each inserted bag is a copy of $B_t$ extended by one vertex that lies in no other bag, this yields a linear decomposition of width $\leq k+1$.
\end{proof}
 \section{Apices, Clique-Sums, and the Structure Theorem}
\label{sec:boundary}

In this final section, we assemble the proof of \cref{thm:main}.
By the Graph Minor Structure Theorem (\cref{thm:gmst}), every graph excluding a fixed minor is built by clique-sums over bounded-size sets from graphs that are drawn on a surface of bounded Euler genus with boundedly many vortices of bounded width, after deleting boundedly many apices.
\Cref{sec:structure,app:minors} handle the drawn graphs and their minors.
It remains to handle apices (\cref{lem:apices}) and clique-sums (\cref{lem:clique-sums}), which can be disregarded by a result of Neuen and Seppelt~\cite{neuen_distinguishing_2026}. Both require slightly increasing the size of the complete graph.
Combining these with \cref{thm:clique} for planar graphs with one vortex yields \cref{thm:main}.

We first formally state the Graph Minor Structure Theorem.
For a graph class $\mathcal{F}$ and a graph $F$, write $\dd_{\mathcal{F}}(F)$ for the \emph{deletion distance of $F$ to $\mathcal{F}$}, that is, the minimal size $|S|$ of set $S\subseteq V(F)$ such that $F - S \in \mathcal{F}$.
Assuming that $\mathcal{F}$ contains the empty graph, this is well-defined.

For two graphs $F_1$ and $F_2$ with $V(F_1) \cap V(F_2) = S$, both containing a clique on $S$, write $F_1 \oplus_S F_2$ for any graph obtained from the union of $F_1$ and $F_2$ by deleting any subset of edges from $S$, a \emph{$|S|$-clique-sum} of $F_1$ and $F_2$.
For a graph class $\mathcal{F}$, write $\mathcal{F}^{\oplus s}$ for the closure of $\mathcal{F}$ under $s'$-clique-sums for $s' \leq s$.

For $e, \ell, k, d \geq 0$, write
\[
    \cA_{e,\ell,k,d} \coloneqq \{F \mid \dd_{\mV_{e,\ell,k}}(F) \leq d\}
\]
for the class of graphs that have at most $d$ \emph{apices} over $\mV_{e,\ell,k}$, the minor-closure of
$\cV_{e,\ell,k}$. This class is minor-closed.
We use the Graph Minor Structure Theorem in the following form.

\begin{theorem}[Robertson and Seymour \cite{robertson_graph_2003}, see {\cite[Section~1]{joret_complete_2013}}] \label{thm:gmst}
    For every $t \geq 1$, there exist $e, \ell, k, d, s \geq 0$ such that every $K_t$-minor-free graph lies in $\cA_{e,\ell,k,d}^{\oplus s}$.
\end{theorem}

Apices are handled easily. The following argument is  similar to \cite[Section~3]{neuen_distinguishing_2026}.

\begin{lemma} \label{lem:apices}
    Let $d \geq 0$ and $n \geq 1$.
    Let $\cF$ be a graph class that is closed under taking subgraphs.
    If $\mathcal{F} \noto K_n$, then no graph~$F$ of deletion distance $\leq d$ to $\mathcal{F}$ admits an oddomorphism $F \oddto K_{n+d}$.
\end{lemma}
\begin{proof}
    Contrapositively,
    let $S \subseteq V(F)$ be such that $|S| \leq d$ and $F - S \in \cF$, and let $\phi \colon F \oddto K_{n+d}$ be an oddomorphism.
    It holds that $|\phi(S)| \leq d$.
    By \cref{lem:oddo-minors}, 
    there is an oddomorphism $F' \oddto K_{n}$ from some subgraph $F'$ of $F[\phi^{-1}(K_{n+d} - \phi(S))] \in \mathcal{F}$.
\end{proof}

Clique-sums are handled by the following lemma.

\begin{lemma}[{\cite[Corollary~4.2]{neuen_distinguishing_2026}}] \label{lem:clique-sums}
    Let $n \geq 0$ and let $\cF$ be a minor-closed graph class.
    If $\cF \noto K_{n+2}$,
    then $\cF^{\oplus n} \noto K_{n+2}$.
\end{lemma}

This concludes the preparations for the proof of \cref{thm:main}.

\begin{proof}[Proof of \cref{thm:main}]
    By \cref{obs:weak}, it suffices to prove the statement for oddomorphisms rather than weak oddomorphisms.
    We combine the arguments from the preceding sections.
    By \enquote{sufficiently large clique}, we mean a clique whose size depends only on the parameter of the respective graph class such as genus, number/width of vortices etc.
    \begin{enumerate}
        \item By \cref{thm:clique}, there is no oddomorphism from $\cV_k$ into a sufficiently large clique.
        \item By \cref{lem:padding}, there is no oddomorphism from $\cV_{0, 1, k}$ into a sufficiently large clique.
        Indeed, isolated vertices can be mapped arbitrarily as they are even with respect to any oddomorphism.
        \item By \cref{thm:main-reduction}, there is no oddomorphism from $\cV_{e, \ell, k}$ into a sufficiently large clique.
        \item By \cref{cor:minors}, there is no oddomorphism from $\mV_{e, \ell, k}$ into a sufficiently large clique.
        \item By \cref{lem:apices}, there is no oddomorphism from $\mathcal{A}_{e, \ell, k, d}$ into a sufficiently large clique.
        \item By \cref{lem:clique-sums}, there is no oddomorphism from $\mathcal{A}^{\oplus s}_{e, \ell, k, d}$ into a sufficiently large clique.
    \end{enumerate}
    Finally, the theorem follows from \cref{thm:gmst}.
\end{proof}

\begin{remark}\label{rem:size}
The proof of \cref{thm:main} yields $\cA^{\oplus s}_{e,\ell,k,d} \noto K_N$ for all
    \[
        N \geq \max\left\{ \left((2e+\ell)(2k+5)+1\right)(45k+140) + d,\ s+2 \right\}
        = O\left((e+\ell+1)(k+1)^2 + d + s\right),
    \]
    where the $O$ hides an absolute constant.
\end{remark}

\bibliographystyle{plainurl}

\end{document}